\documentclass[reqno,A4paper]{amsart}
\usepackage[all]{xy}
\usepackage{amssymb, comment, hyperref}
\usepackage{amsthm}
\usepackage{amsmath}
\usepackage{MnSymbol}
\usepackage{setspace}
\usepackage{stackrel}
\usepackage{graphicx}
\usepackage{graphics,graphicx}
\usepackage{pgf,color}
\usepackage{xcolor}
\usepackage{epstopdf}
\usepackage{epsfig,textpos,mathrsfs}
\usepackage[normalem]{ulem}

\theoremstyle{plain}
\newtheorem{Theorem}{Theorem}[section]
\newtheorem{Lemma}[Theorem]{{ Lemma}}
\newtheorem{Problem}[Theorem]{{ Problem}}
\newtheorem{Corollary}[Theorem]{{ Corollary}}
\newtheorem{Definition}[Theorem]{{ Definition}}

\newtheorem{Remark}[Theorem]{{ Remark}}
\newtheorem{Proposition}[Theorem]{Proposition}

\def \cO{\mathcal O}

\def \N {\mathbb N}

\def \I {\mathcal I}

\def \K {\mathcal K}

\def \Z {\mathbb Z}

\begin{document}
	

		\title[Bohr Kernel and its Applications]{Algebraic and Dynamical Characterization of Bohr Kernel and its Applications}
	
		\author{Sayan Goswami and Anima Nagar}
	
	\address{Department of Mathematics, Indian Institute of Technology Delhi,
		Hauz Khas, New Delhi 110016, INDIA.}
	
	\email{sayan92m@gmail.com, and anima@maths.iitd.ac.in}
	
	\subjclass[2020]{ 22A15, 37B05, 37B20, 54D80}
	\keywords{ Bohr compactification, Stone-\v{C}ech Compactification, Bohr kernel, $Bohr_0$ recurrent point, Difference set, Maximal equicontinuous factor}

\makeatother
\maketitle

	\begin{abstract} We look into the Bohr compactification $b \mathbb{Z} $ of the integers $\mathbb{Z}$ and study its properties by considering it as a canonical factor of the Stone-\v{C}ech Compactification $\beta \mathbb{Z}$. For  the canonical homomorphism $\pi : \beta\mathbb{Z} \to b\mathbb{Z}$, we study algebraic and combinatorial properties of the Bohr kernel $\ker\pi = \pi^{-1}(\{0_{b\mathbb{Z}}\})$.    We characterize $\text{Bohr}_0$ sets via the Bohr kernel and establish that the Bohr closure of any syndetic difference set contains a symmetric open neighborhood of  $0_{b\mathbb{Z}} \in b\mathbb{Z}$. We also characterize piecewise $\mathrm{Bohr}_0$ sets and show that their difference sets are $\mathrm{Bohr}_0$. In particular we investigate Boshernitzan and Glasner's problem concerning whether the difference set of a syndetic set contains $\text{Bohr}_0$ sets. We also prove that  $b \mathbb{Z}$  is the maximal equicontinuous factor of $\beta\mathbb{Z}$.
 
 Finally, we extend such a study to topological dynamics and derive the maximal equicontinuous factor of the discrete dynamical system $ (X,T) $. We further define and  characterize $\mathrm{Bohr}_0$-recurrent points in $(X,T)$.
\end{abstract}
	\smallskip

	\section{Introduction:}

    A central theme in ergodic theory, topological dynamics, and combinatorial number theory is the study of recurrence properties of subsets of the integers $\mathbb{Z}$ and the structure of difference sets of ``large" sets. By the \emph{Poincaré's recurrence theorem} and \emph{Furstenberg's correspondence principle}, if $A \subseteq \mathbb{Z}$ has positive upper Banach density, then its difference set $A - A = \{a - b : a, b \in A\}$ is a set of measurable recurrence (a \emph{Poincaré set}). Its topological counterpart, originating in \emph{Birkhoff's recurrence theorem,} concerns syndetic subsets of $\mathbb{Z}$. As shown by Boshernitzan and Glasner in \cite{Gl}, if $S\subseteq \mathbb{Z}$ is a syndetic set, then $S-S$ contains a set of the form topological return times $N(U, U) = \{n \in \mathbb{Z} : T^n U \cap U \neq \emptyset\}$ for some minimal dynamical system $(X, T)$ and an nonempty open set $U \subseteq X$.

A fundamental question in this topic is how closely such difference sets behave with the neighborhoods of zero in the Bohr topology on $\mathbb{Z}$. Recall that a subset $B \subseteq \mathbb{Z}$ is a \emph{Bohr neighborhood of zero} (or a \emph{$\text{Bohr}_0$ set}) if it contains a set of the form $$B = B(\Gamma; U) = \{n \in \mathbb{Z} : n\gamma_j \in U \text{ for } 1 \le j \le k\}$$ for some finite set of frequencies $\Gamma = \{\gamma_1, \dots, \gamma_k\} \subset \mathbb{T} = \mathbb{R}/\mathbb{Z}$ and an open neighborhood $U$ of zero in $\mathbb{T}$ inherited from the subspace topology of $\mathbb{R}^2$, or equivalently, if $B$ contains the preimage of some open neighborhood $V$ of the identity $0_{b\mathbb{Z}}$ in the \emph{Bohr compactification} $b\mathbb{Z}$ of $\mathbb{Z}$.

For iterated difference sets, classical theorems of \emph{Bogolyubov} states that if $S \subseteq \mathbb{Z}$ is syndetic (or even of positive upper Banach density), then the fourfold sumset $S - S + S - S$ always contains a $\text{Bohr}_0$ set. \emph{Geroldinger and Ruzsa} (see \cite{GR, Ber}) had asked  if $A \subseteq \mathbb{Z}$ has positive upper Banach density then whether $A - A$ contains any $\text{Bohr}_0$ set. Recently, \emph{Griesmer} \cite{Gr} provided a negative answer to this question. When the hypothesis on the set is strengthened from positive upper Banach density to syndeticity, the question of whether a single difference set must contain a $\text{Bohr}_0$ set was posed by  \emph{Boshernitzan and Glasner} \cite[Problem (A$^{\prime}$)]{Gl}:
	
\begin{Problem}\cite[Problem (A$^{\prime}$)]{Gl} \label{pr}
    Given a syndetic subset $S \subset \mathbb{Z}$, is $S - S$ a Bohr neighborhood of zero?  
\end{Problem}

In this paper, we investigate this problem using the machinary of the `Algebra of Stone-\v{C}ech Compactification $\beta \mathbb{Z}$ of the discrete group $\mathbb{Z}',$ and its relation with the Bohr compactification $b\mathbb{Z}$ of $\mathbb{Z}.$ In Theorem \ref{ans}, we prove a relatively weak answer of the Problem \ref{pr} by showing that the Bohr closure of any syndetic difference set always contains open neighborhood of $0_{b\mathbb{Z}}$ in $b\mathbb{Z}$. Infact our proof of Theorem \ref{ans} immediately proves Theorem \ref{ans1} which states that Bohr closure of any syndetic set always contains a translation of an open neighborhood of $0_{b\mathbb{Z}}$ in $b\mathbb{Z}$. It is known that if $A$ is any set of positive upper Banach density, then $A-A$ is syndetic (see Furstenberg \cite{F}). Though  in \cite{Gr}, Griesmer proved that $A-A$ doesn't contain any translation of $Bohr_0$ sets, but in $b\mathbb{Z}$ its closure does contain. This gives an affirmative answer to the topological analogue of the question of \emph{Geroldinger and Ruzsa} \cite{GR}.

In \cite{BFW}, \emph{Bergelson, Furstenberg, and Weiss} introduced the notions of \emph{piecewise $Bohr_0$ sets}. These sets are useful to study the combinatorial properties of difference sets. In section \ref{bfw}, we prove the algebraic characterization of \emph{piecewise $Bohr_0$ sets} and study their combinatorial properties.

In a discrete dynamical system $(X,T),$ a point $x\in X$ is said to be a $Bohr_0$ recurrent point if and only if for every open set $U\subseteq X,$ the return $\{n\in \mathbb{Z}: T^nx\in U\}$ is a $Bohr_0$ subsets of $\mathbb{Z}.$ As an application of our results, in Theorem \ref{prop:bohr0_char}, we also prove a dynamical characterization of $Bohr_0$ recurrent points.

Recently, in \cite{BZ}, the authors investigated Schur ultrafilters in the Stone-Čech compactification of a discrete group and used them to factor onto its Bohr compactification. However, such a construction does not align directly with topological dynamics as there is no analogue of Schur ultrafilters in the theory  of enveloping semigroups. Consequently, our method of factoring via the enveloping semigroup  differs from that of \cite{BZ}. We use such a factoring to determine the maximal equicontinuous factor of $(X,T)$ in Theorem \ref{newmax} and validate our results by an example.

Although our primary results focuses on the integers $(\mathbb{Z}, +)$, the machinery developed here extends naturally to any countable discrete group $G$. Consequently, all results holds in this much broader setting.

\section{Preliminaries}

\subsection{Topological dynamics}
A \emph{discrete dynamical system} (or $\mathbb{Z}$-flow) is a pair $(X, T)$, where $X$ is a compact Hausdorff space (called the phase space) and $T: X \to X$ is a homeomorphism; equivalently, it is a continuous action of the discrete group $\mathbb{Z}$ on $X$ given by $(n, x) \mapsto T^n x$. A non-empty closed subset $Y \subseteq X$ is said to be \emph{$T$-invariant} (or a subsystem) if $T(Y) = Y$. The system $(X, T)$ is called \emph{minimal} if it admits no proper non-empty closed $T$-invariant subsets, which is equivalent to requiring that the orbit $\mathcal{O}_T(x) = \{T^n x : n \in \mathbb{Z}\}$ of every point $x \in X$ be dense in $X$. More generally, $(X, T)$ is \emph{point transitive} if there exists at least one point $x_0 \in X$ whose orbit $\mathcal{O}_T(x_0)$ is dense in $X$, in this case the triple $(X, T, x_0)$ is called a \emph{pointed dynamical system} (or an \emph{ambit}) with the distinguished base point $x_0$.

Given two  systems $(X, T)$ and $(Y, S)$, a continuous surjective map $\psi: X \to Y$ is called a \emph{factor map} or \emph{homomorphism} if it intertwines the actions, i.e., $\psi \circ T = S \circ \psi$ (equivalently, $\psi(T^n x) = S^n \psi(x)$ for all $n \in \mathbb{Z}$ and $x \in X$). In this case, $(Y, S)$ is called a \emph{factor} of $(X, T)$, while $(X, T)$ is referred to as an \emph{extension} of $(Y, S)$. If further $\psi$ is a homeomorphism, then $(X, T)$ and $(Y, S)$ are said to be \emph{dynamically isomorphic} (or \emph{topologically conjugate}). Moreover, for pointed dynamical systems $(X, T, x_0)$ and $(Y, S, y_0)$, a factor map is additionally required to preserve the base points, namely $\psi(x_0) = y_0$. Two points $x, y \in X$ are said to be \emph{proximal} if there exist a net $(n_i)_i$ in $\mathbb{Z}$ and a point $z \in X$ such that $T^{n_i} x \to z$ and $T^{n_i} y \to z$, and  are said to be \emph{distal} if whenever a net $(n_i)_i$ in $\mathbb{Z}$ and a point $z \in X$ satisfy $T^{n_i} x \to z$ and $T^{n_i} y \to z$, one must have $x = y$.

A dynamical system $(X, T)$ is \emph{equicontinuous} if the family of powers $\{T^n : n \in \mathbb{Z}\}$ is equicontinuous; that is, for every $\varepsilon \in \mathcal{U}_X$, there exists an entourage $\delta \in \mathcal{U}_X$ such that $(x, y) \in \delta$ implies $(T^n x, T^n y) \in \varepsilon$ for all $n \in \mathbb{Z}$.

	For the system $(X, T)$ an equicontinuous factor $\pi_{eq}: (X, T) \to (X_{eq}, T_{eq})$ is called \emph{the maximal equicontinuous factor (MEF)} of $(X, T)$ if it satisfies the following universal property: for every equicontinuous dynamical system $(Y, S)$ and every factor map $f: (X, T) \to (Y, S)$, there exists a unique factor map $g: (X_{eq}, T_{eq}) \to (Y, S)$ such that $f = g \circ \pi_{eq}$, making the following diagram commute:

\xymatrixrowsep{12mm}
\xymatrixcolsep{15mm}	
\begin{align*}
	\xymatrix{
		(X, T) \ar[r]^{\pi_{eq}} \ar[rd]_{f}
		&   (X_{eq}, T_{eq})  \ar@<-5pt>[d]_{g}\\
		&	(Y, S) 		}
\end{align*}

The maximal equicontinuous factor is defined uniquely up to a canonical dynamical isomorphism. (Equivalently, $X_{eq} = X / S_{eq}$, where $S_{eq}$ is the \emph{equicontinuous structure relation} — the smallest closed $T \times T$-invariant equivalence relation on $X$ such that the quotient system is equicontinuous.)

Every compact Hausdorff space $X$ has an unique \emph{uniformity} $\mathcal{U}_X$ whose members are the neighborhoods of the diagonal $\Delta_X = \{(x, x) : x \in X\} \subseteq X \times X$.  Given an entourage $\alpha \in U$ and a point $ x \in  X $ the $ \alpha $-neighborhood of $ x $ is given by $ \{y \in X :(y, x) \in \alpha\} $, and using these sets as
a neighborhood base at $ x $ the uniform structure gives the topology on $ X $. Equicontinuity can also be defined using uniformity.

	A system $(X, T)$ fulfills the \emph{Furstenberg condition} if for every entourage $\alpha \in \mathcal{U}$ there exists an entourage $\beta \in \mathcal{U}$ such that whenever $(T^n(x), x) \in \beta$ and $(y, x) \in \beta$ for some $n \in \N$, then $(T^n(y), x) \in \alpha$ [Definition 1, \cite{agn}].

A point $ x \in X $ is called \emph{almost automorphic} if for every
net $ \{n_i\}_i $  in $ T $ with $ T^{n_i}x \to y $ for some $ y \in X $ it holds that $ T^{-n_i} y \to x $.  We recall,

\begin{Theorem}[Theorem 3, \cite{agn}]  \label{fc}
	The Furstenberg condition is equivalent to equicontinuity of the flow,
	and these equivalent properties imply that every point in X is an almost automorphic	point.
\end{Theorem}

\bigskip

 We refer to \cite{A, E} for details on enveloping semigroup. Note that the action taken there were right actions and for the left actions that we consider here, our notation are as in \cite{NS}. Also for a set $A$, we will use the notation $\operatorname{cl} A$ to denote its closure.

For the discrete dynamical system $(X, T)$ define $\mathcal{T}:=\{T^n : n \in \mathbb{Z}\}$. The \emph{Ellis enveloping semigroup} of $(X, T)$, denoted by $E(X, T)$, is defined as the closure $$E(X, T) = \operatorname{cl}{\mathcal{T}} \subseteq X^X$$ in the product topology (the topology of pointwise convergence on $X^X$). With the composition of maps, $(E(X, T),\circ )$ is a compact Hausdorff right-topological semigroup in which left translation by elements of $\mathcal{T}$ is continuous. 

Enveloping semigroups provide a powerful tool in the abstract theory of topological dynamics. Since $\mathcal{T} \cong \mathbb{Z}$, the Stone-Čech compactification $\beta\mathbb{Z}$ acts as a universal enveloping semigroup for any discrete dynamical system $(X, T)$. By the universal property of $\beta\mathbb{Z}$, the inclusion map taking $n\in \mathbb{Z}$ into $T^n\in E(X,T)$  induces a unique continuous surjective semigroup homomorphism from $\beta\mathbb{Z}$ onto $E(X, T)$ given by $$\Theta : \beta\mathbb{Z} \to E(X, T), \quad \Theta(p) = p\text{-}\lim_{n \in \mathbb{Z}} T^n := T^p.$$ Thus $E(X, T) =\{T^p: p \in \beta \mathbb{Z}\}$ is a factor of $\beta\mathbb{Z}$. Explicitly, by the definition of the product topology on $X^X$,  for any ultrafilter $p \in \beta\mathbb{Z}$ and any point $x \in X$, $$p \cdot x = \Theta(p)(x) = p\text{-}\lim_{n \in \mathbb{Z}} T^n( x) = T^p(x),$$
which is uniquely characterized by the property that for every $y \in X$:
$$\Theta(p)(x) = y \iff \text{for every open neighborhood } U \text{ of } y \text{ in } X, \{n \in \mathbb{Z} : T^n x \in U\} \in p.$$

 Again this implies that for the pointed dynamical  system $(X,T,x_0)$, considering the actions as above, $\beta \mathbb{Z} \cdot x_0 = E(X,T)(x_0) = X$. Thus we can consider the homomorphism $\Theta: \beta \Z \cdot x_0 \to E(X,T)(x_0)$, defined as $\Theta(p \cdot x_0) = \Theta(p)(x_0) = T^p(x_0)$.

 $I \subset E(X, T)$ is a \emph{minimal (left) ideal} if $E(X, T) \circ I \subset I$ and $I$ is minimal with this property. Idempotents in a minimal ideal are called \emph{minimal idempotents}. Let $J_I \subset I$ be the set of all idempotents in a minimal ideal $I$. Then we have $T^p \circ T^u = T^p$ for $T^p \in I$ and $T^u \in J_I$, $T^u I$ is a group with identity $T^u$, and $I = \bigcup \limits_{T^u \in J_I} T^u I$ is a partition of $I$ into disjoint groups.

 If $T^u, T^v$ are minimal idempotents in $E(X, T)$, then $T^u \sim T^v$ if $T^u \circ T^v = T^u$ and $T^v \circ T^u = T^v$ ~ is an equivalence relation on the set $J$ of all minimal idempotents in $E(X, T)$. Note that for distinct minimal ideals $I$ and $K$ in $E(X, T)$, for every $T^u \in J_I$ there exists a unique $T^v \in J_K$ such that $T^u \sim T^v$. In fact, $I$ and $K$ are partitioned by minimal idempotents in them in an isomorphic way.

 By a classical theorem of Ellis, a point-transitive system $(X, T, x_0)$ is equicontinuous if and only if $E(X, T)$ is a compact Hausdorff topological group of homeomorphisms.

 \subsection{Algebra of the Stone-\v{C}ech Compactification of discrete semigroup}   In this section we recall some of the basic facts about the Algebra of the Stone-\v{C}ech Compactification of discrete semigroup. Our definitions and notations follow the book of Hindman and Strauss \cite{hs}.
 Let $(S, +)$ be a discrete semigroup (not necessarily commutative). The Stone-\v{C}ech compactification $\beta S$ of $S$ is the set of all ultrafilters on $S$. Identify each integer $s \in S$ with the principal ultrafilter $e(s) = \{A \subseteq S : s \in A\}$. Under this identification, $S$ is a dense, open, discrete subset of $\beta S$. The topology of $\beta S$ is generated by the basis of open sets of the form 
 $$\overline{A} = \{p \in \beta S : A \in p\}$$
 for each $A \subseteq S$. Note that these sets are clopen sets.

 Equipped with this topology, $\beta S$ is a compact Hausdorff space satisfying the following universal property: for any compact Hausdorff space $Y$ and any map $f: S \to Y$, there exists a unique continuous extension $\tilde{f}: \beta S \to Y$ defined by
 $$\tilde{f}(p) = p\text{-}\lim_{s \in S} f(s),$$
 characterized by the property that $\tilde{f}(p) = y$ if and only if for every open neighborhood $W$ of $y$ in $Y$, $\{s \in S : f(s) \in W\} \in p$. The operation on $S$ extends naturally to $\beta S$ by defining, for any $p, q \in \beta S$ and $A \subseteq S$,
 $$A \in p + q \iff \{x \in S : -x + A \in q\} \in p,$$
 where $-x + A = \{y \in S : x + y \in A\}$. Equivalently, in terms of ultralimits, $$p + q = p\text{-}\lim_{x \in S} \left(q\text{-}\lim_{y \in S} (x + y)\right).$$ With this operation, $(\beta S, +)$ is a compact Hausdorff right-topological semigroup: for each $q \in \beta S$, the right translation $\rho_q: p \mapsto p + q$ is continuous on $\beta S$, and for each $x \in S$, the left translation $\lambda_x: q \mapsto x + q$ is continuous on $\beta S$. The set of all idempotents of $(\beta S, +)$ is denoted by $E(\beta S, +).$ Also for a net $\langle x_n\rangle_n$ in a compact topological space $X,$ and for any ultrafilter $p,$ $p-\lim x_n$ exists and is unique. Also for any continuous function $f:X\to Y,$ $p-\lim f(x_n)=f(p-\lim x_n).$
 
 Using Zorn’s lemma one can show that $ (\beta S, +) $ contains minimal left ideals (which are minimal with respect to  inclusion). A well-known fact is that the union of such minimal left ideals  is a minimal two-sided ideal, denoted by $ K(\beta S,+) $.

 A set $A \subseteq \mathbb{Z}$ is \emph{thick} if and only if there exists a left ideal $L\subset \beta \mathbb Z$ such that $L\subset \overline A$, \emph{syndetic} if $A$ has bounded gaps i.e. $A + \{0, 1, \dots, N\} = \mathbb{Z}$ for some $N \in \mathbb{N}$, and is said to be \emph{piecewise syndetic} if there exists a finite set $F$ such that $\bigcup\limits_{t\in F}(A+t)$ is thick; i.e. it contains translation of any finite subset of $\mathbb{Z}.$ $ A $ is a \emph{central set} if it belongs to a minimal idempotent in $\beta S$.
 
  A subset $A \subseteq \mathbb{Z}$ is called an \emph{IP set} if there exists an injective sequence $\langle x_n \rangle_n$ in $\Z$ such that  
 \[
 A = FS\left(\langle x_n \rangle_n \right) = \left\{ \sum_{n \in \alpha} x_n : \alpha \in \mathcal{P}_{f}(\mathbb{N}) \right\}.
 \] where $\mathcal{P}_{f}(\mathbb{N})$ denote the collection of all nonempty finite subsets of $\mathbb{N}$. 
 
 Finite $IP$ structures are central to combinatorial number theory and essential for our purposes. It can be shown that every member of the idempotents of $ (\beta S, +) $  contains an IP set,

 For $r \in \mathbb{N}$, a subset $A \subseteq \mathbb{Z}$ is an \emph{$IP_r$ set} if there exist $x_1, \dots, x_r \in \mathbb{Z}$ such that
 $$\text{FS}\left((x_i)_{i=1}^r\right) = \left\{\sum_{i \in \alpha} x_i : \emptyset \neq \alpha \subseteq \{1, \dots, r\}\right\} \subseteq A.$$
 
 A subset $B \subseteq \mathbb{Z}$ is an \emph{$IP_r^*$} set if it intersects every $IP_r$ set in $\mathbb{Z}$; that is, $\text{FS}\left((x_i)_{i=1}^r\right) \cap B \neq \emptyset$ for every sequence $(x_i)_{i=1}^r$ in $\mathbb{Z}$.

 We will need the following  well known result (see Furstenberg \cite{F}). But for the sake of completeness here we provide a short elementary proof.
 \begin{Lemma}\label{ipr}
 	Let $S \subseteq \mathbb{Z}$ be a syndetic set. Then there exists $r \in \mathbb{N}$ such that $S - S$ is an $IP_r^*$ set.
 \end{Lemma}
 \begin{proof}
 	Since $S$ is syndetic, there exists $N \in \mathbb{N}$ such that $S + \{0, 1, \dots, N\} = \mathbb{Z}$. Set $r = N + 1$, and let $x_1, \dots, x_r \in \mathbb{Z} $ be arbitrary. Consider the $r + 1$ prefix sums $w_0 = 0$ and $w_k = \sum_{i=1}^k x_i$ for $1 \le k \le r$. By the definition of syndeticity, for each $0 \le k \le r$ there exist $s_k \in S$ and $j_k \in \{0, 1, \dots, N\}$ such that $w_k = s_k + j_k$. By the Pigeonhole Principle, since there are $r + 1 = N + 2$ sums and only $N + 1$ possible shifts in $\{0, 1, \dots, N\}$ are available, there exist indices $0 \le l < m \le r$ such that $j_l = j_m$. Consequently,
 	$$\sum_{i=l+1}^m x_i = w_m - w_l = (s_m + j_m) - (s_l + j_l) = s_m - s_l \in S - S.$$Thus $\text{FS}(x_1, \dots, x_r) \cap (S - S) \neq \emptyset$. Because $x_1, \dots, x_r \in \mathbb{Z}$ were arbitrary, $S - S$ is an $IP_r^*$ set.
 \end{proof}

 \subsection{The Bohr Compactification $b\mathbb{Z}$ and $\text{Bohr}_0$ Sets}

 Let $\mathbb{T} = \mathbb{R}/\mathbb{Z}$ denote the circle group equipped with the subspace topology of $\mathbb{R}^2.$ Let $\mathbb{T}_d$ denote the group of all characters $\text{Hom}(\mathbb{Z}, \mathbb{T}) \cong \mathbb{T}$ endowed with the discrete topology. The Bohr compactification $b\mathbb{Z}$ of $(\mathbb{Z}, +)$ is the Pontryagin dual of $\mathbb{T}_d$, which is the closure of $\mathbb{Z}$ inside the compact product group $\mathbb{T}^{\mathbb{T}_d}$ under the canonical evaluation map

 $$\iota: \mathbb{Z} \to b\mathbb{Z}, \quad \iota(n) = (n\gamma)_{\gamma \in \mathbb{T}}.$$
 The pair $(b\mathbb{Z}, \iota)$ satisfies the universal property for compact topological groups:
\begin{enumerate}
    \item $b\mathbb{Z}$ is a compact Hausdorff topological group, $\iota: \mathbb{Z} \to b\mathbb{Z}$ is an injective group homomorphism with dense image $\iota(\mathbb{Z})$ in $b\mathbb{Z}$, with the unity $0_{b\mathbb{Z}}=\iota(0).$

    \item  and every homomorphism from $\mathbb{Z}$ into a compact Hausdorff topological group $G$ factors uniquely through $\iota$ via a continuous group homomorphism from $b\mathbb{Z}$ to $G$.

\end{enumerate}

By the definition of the product topology on $\mathbb{T}^{\mathbb{T}_d}$, a neighborhood basis at the identity element $0_{b\mathbb{Z}} \in b\mathbb{Z}$ is given by sets of the form$$V(\Gamma; U) = \{y \in b\mathbb{Z} : y(\gamma) \in U \text{ for all } \gamma \in \Gamma\},$$ where $\Gamma \subset \mathbb{T}_d$ is a finite set of frequencies and $U$ is an open neighborhood of unity in $\mathbb{T}$.

 Pulling these basic neighborhoods back to $\mathbb{Z}$ via $\iota$ bridges the combinatorial and topological definitions of Bohr sets:
\begin{Definition}[Combinatorial definition of $\text{Bohr}_0$ set]
     A subset $A \subseteq \mathbb{Z}$ is a $\text{Bohr}_0$ set if there exist a finite subset $\Gamma = \{\gamma_1, \dots, \gamma_k\} \subset \mathbb{T}$ and an open neighborhood $U$ of zero in $\mathbb{T}$ such that $$B(\Gamma; U) = \{n \in \mathbb{Z} : n\gamma_j \in U \text{ for } 1 \le j \le k\} \subseteq A.$$
\end{Definition}

Because $\iota(n)(\gamma) = n\gamma \pmod 1$, we have $B(\Gamma; U) = \iota^{-1}(V(\Gamma; U))$. Pulling these basic neighborhoods back to $\mathbb{Z}$ via $\iota$ we have the following topological definition of $\text{Bohr}_0$ set.

\begin{Definition}[Topological definition of $\text{Bohr}_0$ set]
       Therefore, a set $A \subseteq \mathbb{Z}$ is a $\text{Bohr}_0$ set if and only if there exists an open neighborhood $V \subseteq b\mathbb{Z}$ of $0_{b\mathbb{Z}}$ such that $$\iota^{-1}(V) \subseteq A.$$
\end{Definition}

Because $b\mathbb{Z}$ is a compact Hausdorff space, the universal property of $\beta\mathbb{Z}$ guarantees that the canonical embedding $\iota: \mathbb{Z} \to b\mathbb{Z}$ extends uniquely to a continuous map $\pi: \beta\mathbb{Z} \to b\mathbb{Z}$ defined by $$\pi(p) = \pi (p-\lim n)=p-\lim \pi(n)=p-\lim \iota (n).$$ Since $\iota(\mathbb{Z})$ is dense in $b\mathbb{Z}$ and $\pi(\beta\mathbb{Z})$ is a compact (hence closed) subset of $b\mathbb{Z}$ containing $\iota(\mathbb{Z})$, the map $\pi$ is surjective.

In \cite{BFW}, \emph{Bergelson, Furstenberg and Weiss} introduced the notions of Piecewise $\mathrm{Bohr}_0$ set. These sets play an important role in the study of difference sets. A set $A \subseteq \mathbb{Z}$ is called a thick set if it contains translation of any given finite set. 

\begin{Definition}\cite[Piecewise $\mathrm{Bohr}_0$ set]{BFW}\label{def:pwb0}
	A subset $A \subseteq \mathbb{Z}$ is called a \emph{piecewise $\mathrm{Bohr}_0$ set} (abbreviated \emph{$\mathrm{PWB}_0$ set}) if there exist a $\mathrm{Bohr}_0$ set $B \subseteq \mathbb{Z}$ and a thick set $Q \subseteq \mathbb{Z}$ such that $B \cap Q \subseteq A$.
\end{Definition}

\section{Our Results}
\subsection{Algebraic Properties of Bohr Compactification}

In this section we study the relation between the Bohr Compactification and the Stone-\v{C}ech compactification of the set of integers $\mathbb{Z}$ and derive some combinatorial properties. 

\begin{Proposition}\label{first}
    The canonical extension $\pi: (\beta\mathbb{Z}, +) \to (b\mathbb{Z}, +_b)$ is a continuous semigroup homomorphism.
\end{Proposition}

\begin{proof}
    Let $p, q \in \beta\mathbb{Z}$. Using the continuity of $\pi$, the fact that $\iota$ is a homomorphism on $\mathbb{Z}$, we have:
    
    $$\begin{aligned} \pi(p + q) &= \pi\left(p\text{-}\lim_{x \in \mathbb{Z}} \left(q\text{-}\lim_{y \in \mathbb{Z}} (x + y)\right)\right) \\ 
    &= p\text{-}\lim_{x \in \mathbb{Z}} \left(q\text{-}\lim_{y \in \mathbb{Z}} \iota(x + y)\right) \\ 
    &= p\text{-}\lim_{x \in \mathbb{Z}} \left(q\text{-}\lim_{y \in \mathbb{Z}} (\iota(x) + \iota(y))\right) \\ 
    &= \left(p\text{-}\lim_{x \in \mathbb{Z}} \iota(x)\right) +_b \left(q\text{-}\lim_{y \in \mathbb{Z}} \iota(y)\right) = \pi(p) +_b \pi(q). \quad \blacksquare \end{aligned}$$
\end{proof}

The preimage of the identity, $\pi^{-1}(\{0_{b\mathbb{Z}}\})$, is a closed subsemigroup of $(\beta\mathbb{Z}, +)$.
\begin{Definition}[\emph{Bohr kernel}]
   The set $\ker \pi=\pi^{-1}(\{0_{b\mathbb{Z}}\})$ is called the \emph{Bohr kernel} in $\beta \mathbb{Z}.$
\end{Definition}

 For any idempotent ultrafilter $e \in E(\beta\mathbb{Z},+)$, we have $\pi(e) = \pi(e + e) = \pi(e) + \pi(e)$ in the group $b\mathbb{Z}$, which forces $\pi(e) = 0_{b\mathbb{Z}}$. Thus, $E(\beta\mathbb{Z},+) \subseteq \overline{\ker \pi}$.

We now establish the exact correspondence between $\text{Bohr}_0$ subsets of $\mathbb{Z}$ and the Bohr kernel in $\beta\mathbb{Z}$.

\begin{Theorem}\label{charac}
    Let $A \subseteq \mathbb{Z}$. The following statements are equivalent:
    \begin{enumerate}
        \item $A$ is a $\text{Bohr}_0$ set.
        
        \item There exists an open neighborhood $V$ of $0_{b\mathbb{Z}}$ in $b\mathbb{Z}$ such that $\pi^{-1}(V) \subseteq \overline{A}$.

        \item $\ker \pi \subseteq \overline{A}$ (equivalently, $A \in p$ for every ultrafilter $p \in \beta\mathbb{Z}$ satisfying $\pi(p) = 0_{b\mathbb{Z}}$).
    \end{enumerate}

\end{Theorem}

\begin{proof}
    (1 $\implies$ 2): Suppose $A$ is a $\text{Bohr}_0$ set. Then there exists an open neighborhood $V \subseteq b\mathbb{Z}$ of $0_{b\mathbb{Z}}$ such that $\iota^{-1}(V) \subseteq A$.
Let $p \in \pi^{-1}(V)$, so that $\pi(p) = p\text{-}\lim_{n \in \mathbb{Z}} \iota(n) \in V$. Hence $$\{n \in \mathbb{Z} : \iota(n) \in V\} = \iota^{-1}(V) \in p.$$ Because $\iota^{-1}(V) \subseteq A$, we have $A \in p$, which means $p \in \overline{A}$. Since $p \in \pi^{-1}(V)$ is arbitrary, we have $\pi^{-1}(V) \subseteq \overline{A}$.

(2 $\implies$ 3): Since $0_{b\mathbb{Z}} \in V$, we trivially have $\ker \pi \subseteq \pi^{-1}(V)$. Combining this with $\pi^{-1}(V) \subseteq \overline{A}$ we have $\ker \pi \subseteq \overline{A}$.

(3 $\implies$ 1): Suppose $\ker \pi \subseteq \overline{A}$.  As $K = \beta\mathbb{Z} \setminus \overline{A} = \overline{\mathbb{Z} \setminus A}$ is a closed, and therefore compact, subset of $\beta\mathbb{Z}$. Since $\pi: \beta\mathbb{Z} \to b\mathbb{Z}$ is continuous and $b\mathbb{Z}$ is Hausdorff, the image $\pi(K)$ is a compact, and hence closed, subset of $b\mathbb{Z}$.
Because $\ker \pi \subseteq \overline{A}$, we have $K \cap \ker \pi = \emptyset$, which implies $0_{b\mathbb{Z}} \notin \pi(K)$. Define $V = b\mathbb{Z} \setminus \pi(K)$. Then $V$ is an open neighborhood of $0_{b\mathbb{Z}}$ in $b\mathbb{Z}$ satisfying $$\pi^{-1}(V) = \beta\mathbb{Z} \setminus \pi^{-1}(\pi(K)) \subseteq \beta\mathbb{Z} \setminus K = \overline{A}.$$ Intersecting both sides with $\mathbb{Z}$ we have, $$\iota^{-1}(V) = \pi^{-1}(V) \cap \mathbb{Z} \subseteq \overline{A} \cap \mathbb{Z} = A.$$ Thus, $A$ is a $\text{Bohr}_0$ set.
\end{proof}

\begin{Theorem}\label{member}
     Let $\pi: \beta\mathbb{Z} \to b\mathbb{Z}$ be the canonical continuous surjective homomorphism, and let $\ker \pi$ denote the Bohr kernel $\beta \mathbb{Z}$. The following properties hold:
\begin{enumerate}
    \item If $p, q \in \overline{\ker \pi}$, then $p + q \in \overline{\ker \pi}$; hence, $\overline{\ker \pi}$ is a closed subsemigroup of $(\beta\mathbb{Z}, +)$.

    \item For every $p \in \beta\mathbb{Z}$, $p + (-p) \in \overline{\ker \pi}$.

    \item For every $p \in \overline{\ker \pi}$ and every $n \in \mathbb{Z}$, $n \cdot p \in \overline{\ker \pi}$.

    \item $\overline{\ker \pi}$ is a two sided ideal of the multiplicative semigroup $(\beta\mathbb{Z}, \cdot)$.
\end{enumerate}     
\end{Theorem}

\begin{proof}
 $\textbf{(1)}$   Because $b\mathbb{Z}$ is a Hausdorff space, the singleton $\{0_{b\mathbb{Z}}\}$ is closed in $b\mathbb{Z}$. Since $\pi: \beta\mathbb{Z} \to b\mathbb{Z}$ is continuous, the preimage $\ker \pi$ is a closed (and hence compact) subset of $\beta\mathbb{Z}$, meaning $\overline{\ker \pi} = \ker \pi$. Furthermore, because $\mathbb{Z}$ is dense in $\beta\mathbb{Z}$, $\ker \pi$ is non-empty (in particular, $e(0) \in \ker \pi$).

Let $p, q \in \ker \pi$. So $\pi(p) = \pi(q) = 0_{b\mathbb{Z}}$. Since $\pi: (\beta\mathbb{Z}, +) \to (b\mathbb{Z}, +_b)$ is a semigroup homomorphism, we have$$\pi(p + q) = \pi(p) +_b \pi(q) = 0_{b\mathbb{Z}} +_b 0_{b\mathbb{Z}} = 0_{b\mathbb{Z}}.$$ Thus $p + q \in \ker \pi$, establishing that $\ker \pi$ is a closed subsemigroup of $(\beta\mathbb{Z}, +)$.

$\textbf{(2)}$  Let $p \in \beta\mathbb{Z}$, and let $-p$ be the image of $p$ under the continuous extension of the inversion map $n \mapsto -n$. By the definition of $-p$, we have  $$\pi(-p) = (-p)\text{-}\lim_{n \in \mathbb{Z}} \pi(n) = p\text{-}\lim_{n \in \mathbb{Z}} \pi(-n).$$  Because $\pi\vert{}_{\mathbb{Z}} = \iota$ is a group homomorphism, $\pi(-n) = -\pi(n)$ for all $n \in \mathbb{Z}$. Moreover, since $b\mathbb{Z}$ is a topological group, the inversion map $y \mapsto -y$ is continuous on $b\mathbb{Z}$ and therefore : $$\pi(-p) = p\text{-}\lim_{n \in \mathbb{Z}} (-\pi(n)) = -\left(p\text{-}\lim_{n \in \mathbb{Z}} \pi(n)\right) = -\pi(p).$$ Applying the additive homomorphism property of $\pi$ yields $$\pi(p + (-p)) = \pi(p) + \pi(-p) = \pi(p) + (-\pi(p)) = 0_{b\mathbb{Z}},$$ which shows that $p + (-p) \in \ker \pi$.

$\textbf{(3)}$ Let $p \in \ker \pi$ and $n \in \mathbb{Z}$. In $(\beta\mathbb{Z}, \cdot)$, left multiplication by $n \in \mathbb{Z}$ is the continuous extension of $x \mapsto nx$, so $n \cdot p = p\text{-}\lim_{x \in \mathbb{Z}} (nx)$. By the continuity of $\pi$, $$\pi(n \cdot p) = \pi\left(p\text{-}\lim_{x \in \mathbb{Z}} (nx)\right) = p\text{-}\lim_{x \in \mathbb{Z}} \pi(nx) = p\text{-}\lim_{x \in \mathbb{Z}} (n\pi(x)).$$ In the topological group $b\mathbb{Z}$, the scalar multiplication map $M_n: b\mathbb{Z} \to b\mathbb{Z}$ defined by $M_n(y) = ny$ is continuous. Consequently, $M_n$ commutes with the $p$-limit:$$\pi(n \cdot p) = p\text{-}\lim_{x \in \mathbb{Z}} M_n(\pi(x)) = M_n\left(p\text{-}\lim_{x \in \mathbb{Z}} \pi(x)\right) = M_n(\pi(p)) = M_n(0_{b\mathbb{Z}}) = 0_{b\mathbb{Z}}.$$Hence, $n \cdot p \in \ker \pi$ for all $n \in \mathbb{Z}$.

$\textbf{(4)}$ First we will show that $\overline{\ker \pi}$ is a left ideal of $(\beta \mathbb{Z},\cdot ).$ Let $p \in \overline{\ker \pi}$ and $q \in \beta\mathbb{Z}$ be arbitrary. 
 By Part (3), $n \cdot p \in \overline{\ker \pi}$ for every $n \in \mathbb{Z}$, which means $\mathbb{Z} \cdot p \subseteq \overline{\ker \pi}$. Because right multiplication $\rho_p: x \mapsto x \cdot p$ is continuous on $(\beta\mathbb{Z}, \cdot)$ and $\mathbb{Z}$ is dense in $\beta\mathbb{Z}$, we have $$q \cdot p = q\text{-}\lim_{n \in \mathbb{Z}} (n \cdot p).$$ Since $n \cdot p \in \overline{\ker \pi}$ for all $n \in \mathbb{Z}$ and $\overline{\ker \pi}$ is closed in $\beta\mathbb{Z}$, the ultralimit $q \cdot p$ belongs to $\overline{\ker \pi}$. Thus, $\beta\mathbb{Z} \cdot p \subseteq \overline{\ker \pi}$.

 Now we will show that $\overline{\ker \pi}$ is a right ideal of $\overline{\ker \pi}$. Let $p \in \overline{\ker \pi}$ and $q \in \beta\mathbb{Z}$. Since $\pi: \beta\mathbb{Z} \to b\mathbb{Z}$ is continuous, we have $$\pi(p \cdot q) = p\text{-}\lim_{n \in \mathbb{Z}}\pi(n \cdot q).$$

For each fixed $n \in \mathbb{Z}$, writing $n \cdot q = q\text{-}\lim_{m \in \mathbb{Z}}(nm)$ and using the continuity of $\pi$ alongwith the property $\pi\vert{}_{\mathbb{Z}} = \iota$, we obtain $$\pi(n \cdot q) = q\text{-}\lim_{m \in \mathbb{Z}}\pi(nm) = q\text{-}\lim_{m \in \mathbb{Z}}n\iota(m) = n\left(q\text{-}\lim_{m \in \mathbb{Z}}\iota(m)\right) = n\pi(q).$$ Thus, $\pi(p \cdot q) = p\text{-}\lim_{n \in \mathbb{Z}}n\pi(q)$.

Consider the group homomorphism $\varphi_q: \mathbb{Z} \to b\mathbb{Z}$ given by $\varphi_q(n) = n\pi(q)$. By the universal property of the Bohr compactification, $\varphi_q$ extends uniquely to a continuous group homomorphism $\widetilde{\varphi}_q: b\mathbb{Z} \to b\mathbb{Z}$ satisfying $\widetilde{\varphi}_q(\iota(n)) = n\pi(q)$ for all $n \in \mathbb{Z}$. Consequently, $$\pi(p \cdot q) = p\text{-}\lim_{n \in \mathbb{Z}}\widetilde{\varphi}_q(\iota(n)) = \widetilde{\varphi}_q\left(p\text{-}\lim_{n \in \mathbb{Z}}\iota(n)\right) = \widetilde{\varphi}_q(\pi(p)).$$ Since $p \in \overline{\ker \pi}$, we have $\pi(p) = 0_{b\mathbb{Z}}$. Because $\widetilde{\varphi}_q$ is a group homomorphism, we have: $$\pi(p \cdot q) = \widetilde{\varphi}_q(0_{b\mathbb{Z}}) = 0_{b\mathbb{Z}}.$$Hence $p \cdot q \in \overline{\ker \pi}$, proving that $\overline{\ker \pi} \cdot \beta\mathbb{Z} \subseteq \overline{\ker \pi}$. 
\end{proof}

\begin{Corollary}
    If $A$ is a $Bohr_0$ set, then there exists infinitely many elements $n\in A,$ and an infinite subset $B\subset A$ such that $n+B,n-B,n\cdot B\subseteq A.$
\end{Corollary}
\begin{proof}
    Let $p=p+p$ be an idempotent. From Theorem \ref{member}, we have $A\in p\cap (p+(-p))\cap p\cdot p.$ Hence choose $$n\in A\cap \{x: -x+A\in p\}\cap \{x:x-A\in p\}\cap \{x:x^{-1}A\in p\}\in p.$$ Then $B= (-n+A)\cap (n-A)\cap A\cap n^{-1}A\in p.$ Which implies $n+B,n-B,n\cdot B\subseteq A.$
\end{proof}

\begin{Corollary}
    If $A$ is a $Bohr_0$ set, then for any $n\in \mathbb{Z}_+,$ and a collection of infinite sets $S_1,\ldots ,S_n \subseteq \mathbb{Z}$, there exist infinitely many elements $m(\neq 0)\in \mathbb{Z}$ and infinite subsets $B_i\subseteq S_i$ for all $i\in \{1,\ldots ,n\})$ such that  $\bigcup\limits_{i=1}^n m\cdot B_i\subseteq A.$
\end{Corollary}
\begin{proof}
    Suppose for each $i=1,2,\ldots ,n$, $q_i$ is an ultrafilter such that $S_i\in q_i.$ Choose a nonprinciple ultrafilter $p\in \overline{\ker \pi}.$ Then from Theorem \ref{member}(4), we have $A\in p\cdot q_i$ for all $i\in \{1,\ldots ,n\}.$ Choose $m\in \bigcap\limits_{k=1}^n \{k:k^{-1}A\in q_i\}\in p.$ So for each $i=1,2,\ldots ,n$, $B_i=m^{-1}A\cap S_i\in q_i.$ Hence $\bigcup\limits_{i=1}^n m\cdot B_i\subseteq A,$ completing the proof.
\end{proof}

\subsection{Combinatorics of Difference Sets}

Through our ultrafilter characterization of $\text{Bohr}_0$ sets Theorem \ref{charac}, Problem \ref{pr} can be reformulated in terms of $\beta\mathbb{Z}$: a syndetic difference set $S - S$ contains a $\text{Bohr}_0$ set if and only if $S - S$ belongs to every ultrafilter in the Bohr kernel $\ker \pi = \{r \in \beta\mathbb{Z} : \pi(r) = 0_{b\mathbb{Z}}\}$. While proving that $S - S \in r$ for all $r \in \ker \pi$ remains open, we establish below that $S - S$ unconditionally belongs to wide classes of ultrafilters in $\ker \pi$, including all algebraic differences $p + (-p)$ and all sums $p + q$ of idempotents (or ultrafilters rich in $IP_r$ sets).

Recall that if $u \in E(\beta\mathbb{Z})$ is an idempotent ultrafilter and $B \in u$, then $B$ is an $IP$ set; hence, for every $r \in \mathbb{N}$, there exist $b_1, \dots, b_r \in \mathbb{Z} \setminus \{0\}$ such that $\text{FS}(b_1, \dots, b_r) \subseteq B$. More generally, let $$\mathcal{U}_{IP} = \{u \in \beta\mathbb{Z} : \forall B \in u, \, \forall r \in \mathbb{N}, \, B \text{ contains an } IP_r \text{ set}\}.$$ Clearly $E(\beta\mathbb{Z}) \subseteq \mathcal{U}_{IP}$.

Our next theorem shows that every member of $\mathcal{U}_{IP}$ goes to $0_{b\mathbb{Z}}$ under the image of $\pi.$ 

\begin{Theorem}\label{thm}
    $\mathcal{U}_{IP} \subseteq \overline{\ker \pi}$; that is, $\pi(u) = 0_{b\mathbb{Z}}$ for every $u \in \mathcal{U}_{IP}$.
\end{Theorem}
\begin{proof}
    First, observe that an ultrafilter $u \in \beta\mathbb{Z}$ belongs to $\mathcal{U}_{IP}$ if and only if $u$ contains every $IP_r^*$ set for every $r \in \mathbb{N}$. Indeed, if $u \in \mathcal{U}_{IP}$ and $A \subseteq \mathbb{Z}$ is an $IP_r^*$ set for some $r \in \mathbb{N}$, then $A \notin u$ would imply $A^c \in u$. By the definition of $\mathcal{U}_{IP}$, $A^c$ would contain an $IP_r$ set $\text{FS}(x_1, \dots, x_r)$, yielding $\text{FS}(x_1, \dots, x_r) \cap A = \emptyset$ and contradicting that $A$ is an $IP_r^*$ set. Thus $A \in u$.

    Let $u \in \mathcal{U}_{IP}$. By the definition of the ultralimit $\pi(u) = u\text{-}\lim_{n \in \mathbb{Z}} \iota(n)$, to prove that $\pi(u) = 0_{b\mathbb{Z}}$ it suffices to show that for every open neighborhood $V$ of $0_{b\mathbb{Z}}$ in $b\mathbb{Z}$, the preimage $\iota^{-1}(V)$ belongs to $u$. But this follows from \cite[Lemma 4.4, Proposition 4.8]{Gl}, and Lemma \ref{ipr}.

\end{proof}

The following theorem shows the class of ultrafilters admitting the difference sets of syndetic sets.

\begin{Theorem}
    Let $S \subseteq \mathbb{Z}$ be a syndetic set. Then $S - S$ belongs to the following families of ultrafilters in $\beta\mathbb{Z}$:

    \begin{enumerate}
        \item For every ultrafilter $p \in \beta\mathbb{Z}$, $S - S \in p + (-p) \in \overline{\ker \pi}$.
        \item If $p, q \in \mathcal{U}_{IP}$, then $S - S \in p + q$.
    \end{enumerate}
\end{Theorem}

\begin{proof}
    \textbf{(1)} Since $S \subseteq \mathbb{Z}$ is syndetic, there exists a finite set $F = \{0, 1, \dots, N\} \subset \mathbb{Z}$ such that $\bigcup\limits_{t \in F} (S + t) = \mathbb{Z}$. Let $p \in \beta\mathbb{Z}$ be an arbitrary ultrafilter. Hence there exists an $t \in F$ such that $S + t \in p$.
By the definition of the inverse ultrafilter $-p$, we have $-(S + t) = -S - t \in -p$. Since $S + t \in p$ and $-(S + t) \in -p$, their difference belongs to $p + (-p)$:
   $$S - S = (S + t) - (S + t) \in p + (-p).$$
   
   Moreover, as shown in Theorem \ref{member}, $\pi(p + (-p)) = \pi(p) -_b \pi(p) = 0_{b\mathbb{Z}}$, so $p + (-p) \in \ker \pi$.

   \textbf{(2)} Put $A = S - S$. By Lemma \ref{ipr}, there exists $r \in \mathbb{N}$ such that $A$ is an $IP_r^*$ set. Assume to the contrary that $A \notin p + q$. Hence $A^c = \mathbb{Z} \setminus A \in p + q$, i.e. $$P := \{x \in \mathbb{Z} : -x + A^c \in q\} \in p.$$ Since $P \in p$, we may choose $x_1, \dots, x_r \in \mathbb{Z}$ such that $$\text{FS}(x_1, \dots, x_r) \subseteq P.$$ For every $s \in \text{FS}(x_1, \dots, x_r)$, we therefore have $-s + A^c \in q$. Since $\text{FS}(x_1, \dots, x_r)$ is a finite set and $q$ is closed under finite intersections, it follows that $$D := \bigcap_{s \in \text{FS}(x_1, \dots, x_r)} (-s + A^c) \in q.$$ Now, using the hypothesis on $q$, we can find $y_1, \dots, y_r \in \mathbb{Z} \setminus \{0\}$ such that  $$\text{FS}(y_1, \dots, y_r) \subseteq D.$$

Put  $$z_i = x_i + y_i, \qquad 1 \le i \le r.$$ We claim that $$\text{FS}(z_1, \dots, z_r) \subseteq A^c.$$ Indeed, for every nonempty subset $H \subseteq \{1, \dots, r\}$, write $$x_H = \sum_{i \in H} x_i, \qquad y_H = \sum_{i \in H} y_i.$$ We have $x_H \in \text{FS}(x_1, \dots, x_r) \subseteq P$ and $y_H \in \text{FS}(y_1, \dots, y_r) \subseteq D$. By the definition of $D$, $$y_H \in -x_H + A^c,$$ which implies $x_H + y_H \in A^c$. Hence,$$\sum_{i \in H} z_i = x_H + y_H \in A^c.$$ This proves that $\text{FS}(z_1, \dots, z_r) \subseteq A^c$, contradicting the fact that $A$ is an $IP_r^*$ set. Therefore, $A = S - S \in p + q$.
\end{proof}

\subsection{On Boshernitzan-Glasner's question}

While the problem \ref{pr} remains an open problem, but the structure inside the Bohr compactification is remarkably regular. We establish that the Bohr closure of any syndetic difference set always contains an open neighborhood of zero. 

\begin{Theorem}\label{ans}
Let $S \subseteq \mathbb{Z}$ be a syndetic set, and let $C = \overline{\iota(S)}^{b\mathbb{Z}}$ denote the Bohr closure of $S$ in the Bohr compactification $b\mathbb{Z}$. Then the Bohr closure of the difference set, $\overline{\iota(S - S)}^{b\mathbb{Z}}$, contains a symmetric open neighborhood of zero in $b\mathbb{Z}$.
\end{Theorem}

\begin{proof}
Since $S$ is syndetic, there exists a finite set $F = \{0, 1, \dots, N\} \subset \mathbb{Z}$ such that $S + F = \mathbb{Z}$. Let $C=\overline{\iota(S)}^{b\mathbb{Z}}.$ So we have
\[
b\mathbb{Z} = \overline{\iota(S + F)}^{b\mathbb{Z}} = \overline{\iota(S) +_b \iota(F)}^{b\mathbb{Z}} = \overline{\iota(S)}^{b\mathbb{Z}} +_b \iota(F) = \bigcup_{t \in F} \left(C + \iota(t)\right).
\]

Since $b\mathbb{Z}$ is a compact Hausdorff topological group, it is a Baire space. As $b\mathbb{Z}$ is a finite union of the closed sets $C + \iota(t)$, the Baire category theorem implies that at least one of these translates, and hence $C$ itself has a non-empty interior in $b\mathbb{Z}$.

Let $O \subseteq C$ be a non-empty open set, and choose $c \in O$. By continuity, there exists an open neighborhood $W$ of the identity $0_{b\mathbb{Z}}$ such that
\[
c + W \subseteq O \subseteq C.
\]
For any $w_1, w_2 \in W$, we have $c + w_1 \in C$ and $c + w_2 \in C$. Taking their difference yields
\[
(c + w_1) -_b (c + w_2) = w_1 -_b w_2 \in C -_b C,
\]
which implies that $W -_b W \subseteq C -_b C$. Since $W$ is an open neighborhood of zero, $W -_b W$ is a symmetric open neighborhood of zero in $b\mathbb{Z}$.

As, $C = \overline{\iota(S)}^{b\mathbb{Z}}$, the product set $C \times C$ is the closure of $\iota(S) \times \iota(S)$ in $b\mathbb{Z} \times b\mathbb{Z}$. The subtraction map $(x, y) \mapsto x -_b y$ is continuous on $b\mathbb{Z} \times b\mathbb{Z}$, and the image of $C \times C$ under this map is a closed set containing $\iota(S - S) = \iota(S) -_b \iota(S)$. Thus,
\[
C -_b C = \overline{\iota(S - S)}^{b\mathbb{Z}}.
\]
Consequently, the open neighborhood $W -_b W$ is entirely contained within the Bohr closure of $S - S$:
\[
W -_b W \subseteq \overline{\iota(S - S)}^{b\mathbb{Z}}.
\]
Setting $B = \iota^{-1}(W -_b W)$, it follows that $B$ is a $Bohr_0$ set and $\iota(B) \subseteq \overline{\iota(S - S)}^{b\mathbb{Z}}$, completing the proof.
\end{proof}

From the technique of proof of the above Theorem \ref{ans}, the following result follows.

\begin{Theorem}\label{ans1}
    Let $S\subseteq \mathbb{Z}$ be a syndetic set, then $\overline{\iota(S)}^{b\mathbb{Z}}$, contains a translation of a symmetric open neighborhood of zero in $b\mathbb{Z}$.
\end{Theorem}

As discussed before from \cite{F}, the above theorem says that if $A\subseteq \mathbb{Z}$ has positive upper Banach density, then $\overline{\iota(A-A)}^{b\mathbb{Z}}$, contains a translation of a symmetric open neighborhood of zero in $b\mathbb{Z}$. But this does not tell  anything about the structure of $\overline{\iota(A-B)}$ if both of $A$ and $B$ have positive upper Banach density. In the next theorem we prove under a stronger hypothesis for the sets $A,B$  a similar result holds.

\begin{Theorem}
    Let $A,B\subseteq \mathbb{Z}$ be piecewise syndetic subsets of $\mathbb{Z}.$ Then
    
    \begin{enumerate}
        \item $\overline{\iota(A-B)}^{b\mathbb{Z}}$, contains a translation of a symmetric open neighborhood of $0_{b\mathbb{Z}}$.

        \item  Infact a much stronger statement holds: $\overline{\iota(A)}^{b\mathbb{Z}}$, contains a translation of a symmetric open neighborhood of $0_{b\mathbb{Z}}$.

         \item  And if $A=B,$ then $\overline{\iota(A-A)}^{b\mathbb{Z}}$, contains a symmetric open neighborhood of $0_{b\mathbb{Z}}$.
    
    \end{enumerate}

\end{Theorem}
\begin{proof}
 $(1)$   Suppose $A,B\subseteq \mathbb{Z}$ are two piecewise syndetic subsets of $\mathbb{Z}.$ Then there exists finite sets $F,G\subseteq \mathbb{Z}$ such that $\bigcup_{t\in F}(A+t)$ and $\bigcup_{s\in G}(B+s)$ are thick. 
    
    First note that every thick set is Bohr dense. Indeed suppose $T$ is a thick set. For every open set $U\subset b\mathbb{Z}$, its finitely many translation covers $b\mathbb{Z}$ and hence $\iota^{-1}(U)$ is syndetic, and hence $T\cap \iota^{-1}(U)\neq \emptyset$. So $\iota (T)$ is dense in $b\mathbb{Z}.$ Hence 

                      \[
\begin{aligned}
b\mathbb{Z}
&=b\mathbb{Z}-_bb\mathbb{Z}\\
&\subseteq
\overline{\bigcup_{t\in F}\iota(A+t)}^{\,b\mathbb{Z}}
-_b
\overline{\bigcup_{s\in G}\iota(B+s)}^{\,b\mathbb{Z}}\\
&\subseteq
\bigcup_{l\in F-G}
\left(
\overline{\iota(A)}^{\,b\mathbb{Z}}
-_b
\overline{\iota(B)}^{\,b\mathbb{Z}}
+_bl
\right)\\
&\subseteq
\bigcup_{l\in F-G}
\left(
\overline{\iota(A-B)}^{\,b\mathbb{Z}}+_bl
\right).
\end{aligned}
\]

    But again from Baire category theorem, we have $\overline{\iota(A-B)}^{b\mathbb{Z}}$ is nonempty and hence the conclusion follows.

    $(2)$ The second assertion holds as $b\mathbb{Z}\subseteq \overline{\bigcup_{t\in F}\iota(A+t)}^{\,b\mathbb{Z}}.$

   $(3)$ The third assertion follows from the second assertion, and the technique of the proof of Theorem \ref{ans}. 
\end{proof}

So, in the Bohr compactification, piecewise syndetic sets shows a difference-set phenomenon: their closures contain translates of neighbourhoods of the identity, much as the difference of two sets of positive upper Banach density does.

\subsection{Piecewise $\mathrm{Bohr}_0$ set}\label{bfw}
We consider piecewise $\mathrm{Bohr}_0$ sets. The following proposition proves the algebraic characterization of piecewise $\mathrm{Bohr}_0$ sets.

\begin{Proposition}\label{minimal}
A subset $A \subseteq \mathbb{Z}$ is a piecewise $\mathrm{Bohr}_0$ set if and only if there exists a minimal left ideal $L$ of $(\beta\mathbb{Z}, +)$ such that $L \cap \ker\pi \subseteq \overline{A}$.
\end{Proposition}

\begin{proof}
$(\Rightarrow)$ Suppose $A \supseteq B \cap C$, where $B$ is a $\mathrm{Bohr}_0$ set and $C$ is thick. Then $\overline{C}$ contains a minimal left ideal $L$ of $(\beta\mathbb{Z}, +)$, and by Theorem~\ref{charac}, $\ker\pi \subseteq \overline{B}$. Hence
\[
    L \cap \ker\pi \subseteq \overline{Q} \cap \overline{B} = \overline{Q \cap B} \subseteq \overline{A}.
\]

$(\Leftarrow)$ Suppose $L$ is a minimal left ideal of $(\beta\mathbb{Z}, +)$ with $L \cap \ker\pi \subseteq \overline{A}$. Since $L$ is closed in $\beta\mathbb{Z}$, the set $K := L \cap \overline{\mathbb{Z} \setminus A}$ is closed and disjoint from $\ker\pi$. For each $p \in \ker\pi$, as $A\in p,$ we can choose a basic clopen neighborhood $\overline{B_p}$ of $p$ which is disjoint from $K$. By compactness of $\ker\pi$, there exist $p_1, \dots, p_m \in \ker\pi$ such that $\ker\pi \subseteq \bigcup\limits_{i=1}^m \overline{B_{p_i}} = \overline{B}$, where $B := \bigcup\limits_{i=1}^m B_{p_i}$ satisfies $\overline{B} \cap K = \emptyset$.

By Theorem~\ref{charac}, $B$ is a $\mathrm{Bohr}_0$ set. Set $C := (\mathbb{Z} \setminus B) \cup A$, so that $B \cap C = B \cap A \subseteq A$. Since
\[
    L \cap \overline{\mathbb{Z} \setminus C} = L \cap \overline{B \setminus A} = \overline{B} \cap \bigl(L \cap \overline{\mathbb{Z} \setminus A}\bigr) = \overline{B} \cap K = \emptyset,
\]
we have $L \subseteq \beta\mathbb{Z} \setminus \overline{\mathbb{Z} \setminus C} = \overline{C}$. As $\overline{C}$ contains the left ideal $L$, the set $C$ is thick, and therefore $A \supseteq B \cap C$ is a piecewise $\mathrm{Bohr}_0$ set.
\end{proof}

The following proposition of the above proposition gives a counterpart of \cite[Theorem 4.39]{hs} for $\mathrm{PWB}_0$ sets.

\begin{Proposition}\label{pwb0_shifts}
Let $A \subseteq \mathbb{Z}$ be a $\mathrm{PWB}_0$ set. Then there exists a minimal idempotent $p \in K(\beta\mathbb{Z}, +)$ such that
\[
    A_p^\star := \{x \in \mathbb{Z} : -x + A \in p\}
\]
is a $\mathrm{Bohr}_0$ set. 
\end{Proposition}

\begin{proof}
By Proposition~\ref{minimal}, there exists a minimal left ideal $L$ of $(\beta\mathbb{Z}, +)$ with $L \cap \ker\pi \subseteq \overline{A}$. Choose a minimal idempotent $p \in L \cap \ker\pi$. For every $q \in \ker\pi$, we have $q + p \in L$ (since $L$ is a left ideal) and $q + p \in \ker\pi$ (since $\ker\pi$ is a subsemigroup of $(\beta\mathbb{Z}, +)$). Hence $q + p \in L \cap \ker\pi \subseteq \overline{A}$. And so $A \in q + p$. Which implies $A_p^\star \in q$. Since $q \in \ker\pi$ was arbitrary, by Theorem~\ref{charac}, we have $A_p^\star$ is a $\mathrm{Bohr}_0$ set. 
\end{proof}

We know that there exists a positive density set $A$ whose difference set is not $Bohr_0$, and till now we don't know if for every syndetic set $S,$ whether $S-S$ is a $Bohr_0$ set. The following corollary proves that the difference set of $\mathrm{PWB}_0$ set is always a $\mathrm{Bohr}_0$ set.

\begin{Corollary}
Let $A \subseteq \mathbb{Z}$ be a $\mathrm{PWB}_0$ set. Then the set 
\[
    \Delta_{\mathrm{cent}}(A) := \bigl\{x \in \mathbb{Z} : A \cap (-x + A) \text{ is central}\bigr\}
\]
is a $\mathrm{Bohr}_0$ set. In particular, $A - A$ is a $\mathrm{Bohr}_0$ set.
\end{Corollary}

\begin{proof}
By the proposition \ref{pwb0_shifts}, there exists a minimal idempotent $p \in K(\beta\mathbb{Z}, +)$ such that $A_p^\star = \{x \in \mathbb{Z} : -x + A \in p\}$ is a $\mathrm{Bohr}_0$ set. Since every $\mathrm{Bohr}_0$ set contains $0$, we have $0 \in A_p^\star$, so $A \in p$. Consequently, for every $x \in A_p^\star$, both $A$ and $-x + A$ belong to $p$, and so $A \cap (-x + A) \in p$ is central. Thus $A_p^\star \subseteq \Delta_{\mathrm{cent}}(A) \subseteq A - A$, so both $\Delta_{\mathrm{cent}}(A)$ and $A - A$ are $\mathrm{Bohr}_0$ sets.

\end{proof}

\begin{Remark}\text{}
\begin{enumerate}
    \item Applied to $A = S - S$ for any set $S$ with $d^*(S) > 0$ (which is $\mathrm{PWB}_0$ by Bergelson–Furstenberg–Weiss \cite{BFW}), this gives a central Bogolyubov theorem: the set of $x \in \mathbb{Z}$ for which $(S - S) \cap (-x + (S - S))$ is central is already a $\mathrm{Bohr}_0$ set (sharpening the classical result that $S - S + S - S$ is $\mathrm{Bohr}_0$).  

    \item It is well known that if $S\subseteq \mathbb Z$ is any infinite set then $S-S$ intersects every $Bohr_0$ set. Hence from Proposition \ref{pwb0_shifts}, it follows that if $A \subseteq \mathbb{Z}$ is a $\mathrm{PWB}_0$ set, then there exist infinitely many elements $a\in A,$ and $b,c\in S$ such that $\{a,a+(b-c)\}\subset A.$
\end{enumerate}
   
\end{Remark}

\subsection{Maximal Equicontinuous factor}

Recall that left translation by $1 \in \mathbb{Z}$, denoted $\lambda_1(p) = 1 + p$, is a homeomorphism of $\beta\mathbb{Z}$ because $\mathbb{Z}$ lies in the topological center $\Lambda(\beta\mathbb{Z})$ of the compact right-topological semigroup $(\beta\mathbb{Z}, +)$. Because $\mathcal{O}_{\lambda_1}(e(0))$ is dense in $\beta\mathbb{Z}$, the triple $(\beta\mathbb{Z}, \lambda_1, e(0))$ is a point transitive dynamical system. Similarly, in the Bohr compactification $(b\mathbb{Z}, +)$ with canonical embedding $\iota: \mathbb{Z} \to b\mathbb{Z}$, translation by the topological generator $a = \iota(1)$, denoted $R_a(y) = y +_b a$, defines a minimal equicontinuous discrete dynamical system $(b\mathbb{Z}, R_a, 0_{b\mathbb{Z}})$.

\begin{Theorem}\label{max}
	Let $\pi: (\beta\mathbb{Z}, +) \to (b\mathbb{Z}, +_b)$ be the canonical continuous surjective homomorphism extending $\iota: \mathbb{Z} \to b\mathbb{Z}$. Then $\pi: (\beta\mathbb{Z}, \lambda_1) \to (b\mathbb{Z}, R_a)$ is the maximal equicontinuous factor of the dynamical system $(\beta\mathbb{Z}, \lambda_1)$.
\end{Theorem}

\begin{proof}
	
	\xymatrixrowsep{12mm}
	\xymatrixcolsep{15mm}	
	\begin{align*}
		\xymatrix{
			(\beta\mathbb{Z}, \lambda_1) \ar[r]^{\pi} \ar[rd]_{q}
			&   (b\mathbb{Z}, R_a)  \ar@<-5pt>[d]^{\tilde{f}}\\
			&	(Y, U) 		}
	\end{align*}                
	
	Here $\lambda_1: \beta\mathbb{Z} \to \beta\mathbb{Z}$ is the continuous extension of the shift $n \mapsto n + 1$ on $\mathbb{Z}$, given by $\lambda_1(p) = 1 + p$, or equivalently, for $p \in \beta\mathbb{Z}$ and $A \subseteq \mathbb{Z}$,
	\[
	A \in \lambda_1(p) \iff A - 1 \in p.
	\]
	Since $\overline{\mathbb{Z}} \cong \overline{\{\lambda_1^n(0) : n \in \mathbb{Z}\}} = \beta\mathbb{Z}$, the dynamical system $(\beta\mathbb{Z}, \lambda_1)$ is point transitive with transitive point $0$. Moreover, because $\pi: (\beta\mathbb{Z}, +) \to (b\mathbb{Z}, +_b)$ is a continuous surjective semigroup homomorphism extending $\iota: \mathbb{Z} \to b\mathbb{Z}$ and $a = \iota(1)$ is the topological generator of $b\mathbb{Z}$, for every $p \in \beta\mathbb{Z}$ we have
	\[
	\pi(\lambda_1(p)) = \pi(1 + p) = \pi(1) + \pi(p) = \iota(1) + \pi(p) = R_a(\pi(p)).
	\]
	Thus $\pi: (\beta\mathbb{Z}, \lambda_1) \to (b\mathbb{Z}, R_a)$ is a factor map onto the equicontinuous system $(b\mathbb{Z}, R_a)$.
	
	Now let $(Y, U)$ be any equicontinuous factor of $(\beta\mathbb{Z}, \lambda_1)$, and let $\rho: (\beta\mathbb{Z}, \lambda_1) \to (Y, U)$ be the factor map. Let $y_0 = \rho(0) \in Y$. Since $\rho$ is a factor map ($\rho \circ \lambda_1 = U \circ \rho$), we have $\rho(n) = \rho(\lambda_1^n(0)) = U^n(y_0)$ for all $n \in \mathbb{Z}$, and hence
	\[
	Y = \rho(\overline{\mathbb{Z}}) = \overline{\{U^n(y_0) : n \in \mathbb{Z}\}}.
	\]
	Because $(Y, U)$ is point transitive and equicontinuous, $(Y, U)$ is minimal. Consequently, $(Y, U)$ is topologically and dynamically isomorphic to a compact monothetic topological group $G$ on which $U$ acts as group translation by a topological generator. Identifying $Y$ with this compact topological group $G$ (with identity element $y_0 = \rho(0)$), the map $f: \mathbb{Z} \to Y$ defined by
	\[
	f(n) = U^n(y_0) = \rho(n) \quad (n \in \mathbb{Z})
	\]
	is a group homomorphism from $(\mathbb{Z}, +)$ into the compact topological group $Y$.
	
	By the universal property of the Bohr compactification $(b\mathbb{Z}, \iota)$, we can uniquely extend $f$ to a continuous group homomorphism $\tilde{f}: b\mathbb{Z} \to Y$ such that $\tilde{f}|_{\mathbb{Z}} = f$, i.e., $\tilde{f} \circ \iota = f$.
	
	Pick any $p \in \beta\mathbb{Z}$. Since both $\pi: \beta\mathbb{Z} \to b\mathbb{Z}$ and $\tilde{f}: b\mathbb{Z} \to Y$ are continuous, they commute with ultralimits. Using $\pi|_{\mathbb{Z}} = \iota$ and the continuity of $\rho$, we obtain
	\begin{align*}
		(\tilde{f} \circ \pi)(p) &= \tilde{f}  (p\text{-}\lim_{n \in \mathbb{Z}} \pi(n)) \\ &= \tilde{f}  (p\text{-}\lim_{n \in \mathbb{Z}} \iota(n))  \\ 
		&= p\text{-}\lim_{n \in \mathbb{Z}} (\tilde{f} \circ \iota)(n) \\
		&= p\text{-}\lim_{n \in \mathbb{Z}} f(n) \\
		&= p\text{-}\lim_{n \in \mathbb{Z}} U^n(y_0) \\
		&= p\text{-}\lim_{n \in \mathbb{Z}} \rho(n) = \rho(p).
	\end{align*}
	Thus $\tilde{f} \circ \pi = \rho$ on $\beta\mathbb{Z}$.
	
	Finally, we verify that $\tilde{f}: (b\mathbb{Z}, R_a) \to (Y, U)$ is a topological factor map. By construction, $\tilde{f}$ is continuous, and since $\rho = \tilde{f} \circ \pi$ is surjective, $\tilde{f}$ is surjective. Furthermore, for every $n \in \mathbb{Z}$,
	\begin{align*}
		(\tilde{f} \circ R_a)(\iota(n)) &= \tilde{f}(\iota(n) + \iota(1)) = \tilde{f}(\iota(n + 1)) = f(n + 1) \\
		&= U^{n+1}(y_0) = U(U^n(y_0)) = U(f(n)) = (U \circ \tilde{f})(\iota(n)).
	\end{align*}
	Since the continuous maps $\tilde{f} \circ R_a$ and $U \circ \tilde{f}$ coincide on the dense subgroup $\iota(\mathbb{Z}) \subseteq b\mathbb{Z}$ and $Y$ is Hausdorff, we have $\tilde{f} \circ R_a = U \circ \tilde{f}$. Thus every factor map $q$ onto an equicontinuous system $(Y, U)$ factors uniquely through $\pi$, proving that $(b\mathbb{Z}, R_a)$ is the maximal equicontinuous factor of $(\beta\mathbb{Z}, \lambda_1)$.
\end{proof}

\begin{Corollary}
	Let $p, q \in \beta\mathbb{Z}$ be proximal in the universal dynamical system $(\beta\mathbb{Z}, \lambda_1)$. Then their projections in the Bohr compactification coincide:
	\[
	\pi(p) = \pi(q),
	\]
	or equivalently, we can say  $p + (-q) \in \overline{\ker \pi}$.

	In other words, if $\pi(p) \neq \pi(q)$, then $p,q$ are distal in $(\beta\mathbb{Z}, \lambda_1)$.
\end{Corollary}

\begin{proof}
	Suppose $p$ and $q$ are proximal. Then there exist a net $(n_i)_{i} \in \mathbb{Z}$ and an element $r \in \beta\mathbb{Z}$ such that
	\[
	n_i + p \longrightarrow r \quad \text{and} \quad n_i + q \longrightarrow r.
	\]
	Hence we have
	\[
	\iota(n_i) +_b \pi(p) \longrightarrow \pi(r) \quad \text{and} \quad \iota(n_i) +_b \pi(q) \longrightarrow \pi(r)
	\]
	in the compact Hausdorff topological group $b\mathbb{Z}$. In any topological group, subtraction is continuous; taking the difference of these two limits gives
	\[
	\pi(p) -_b \pi(q) = \lim_{i} \Big[\big(\iota(n_i) +_b \pi(p)\big) -_b \big(\iota(n_i) +_b \pi(q)\big)\Big] = \pi(r) -_b \pi(r) = 0_{b\mathbb{Z}}.
	\]
	Thus $\pi(p) = \pi(q)$. Since $\pi$ is a group homomorphism, this implies $\pi(p + (-q)) = \pi(p) -_b \pi(q) = 0_{b\mathbb{Z}}$, establishing that $p + (-q) \in \ker \pi$.
\end{proof}

\subsection{$Bohr_0$ recurrent points}

Let us recall the notions of recurrence in topological dynamics. 
\begin{Definition}\label{def:recurrence}
Let $(X, T)$ be a discrete dynamical system. For $U \subset X$, let  $N(x,U) := \{n \in \mathbb{N}: T^n \in U\}$ then the point $x \in X$ is called:
\begin{enumerate}
    \item \emph{recurrent} if for every open neighborhood $U$ of $x$, $N(x, U)$ is infinite.
    \item \emph{uniformly recurrent} if for every open neighborhood $U$ of $x$, $N(x, U)$ is syndetic.
    \item \emph{$\mathrm{Bohr}_0$-recurrent} if for every open neighborhood $U$ of $x$, $N(x, U)$ is a $\mathrm{Bohr}_0$ set.
\end{enumerate}
\end{Definition}

The following proposition gives ultrafilter characterization of $\mathrm{Bohr}_0$-recurrent points.

\begin{Proposition}\label{prop:bohr0_char}
Let $(X, T)$ be a discrete dynamical system and $x \in X$. Then $x$ is $\mathrm{Bohr}_0$-recurrent if and only if $T^u x = x$ for every $u \in \ker\pi$. In particular, every $\mathrm{Bohr}_0$-recurrent point is uniformly recurrent.
\end{Proposition}

\begin{proof}
By Theorem~\ref{charac}, for any open neighborhood $U$ of $x$, the set $N(x, U)$ is a $\mathrm{Bohr}_0$ set if and only if $\ker\pi \subseteq \overline{N(x, U)}$, i.e., $N(x, U) \in u$ for every $u \in \ker\pi$. Now this holds if and only if $u\text{-}\lim_{n \in \mathbb{Z}} T^n x = x$ for every $u \in \ker\pi$, which means $T^u x = x$ for all $u \in \ker\pi$.

Since for every minimal idempotent $u \in E(K(\beta\mathbb{Z}, +)),$ $u \in \ker\pi$, any $\mathrm{Bohr}_0$-recurrent point is uniformly recurrent.
\end{proof}

\begin{Theorem}\label{thm:min_equi_bohr}
For a minimal equicontinuous system $(X, T)$, every point in $X$ is $Bohr_0$ recurrent.
\end{Theorem}

\begin{proof}
Suppose $(X, T)$ is minimal and equicontinuous, and let $x \in X$. The orbit map $\rho : (\beta\mathbb{Z}, \lambda_1) \to (X, T)$ defined by $\rho(p) = T^p x$ is a continuous surjective map. By Theorem \ref{max}, there exists a unique factor map $\tilde{f} : (b\mathbb{Z}, R_a) \to (X, T)$ such that $\tilde{f} \circ \pi = \rho$. In particular, $\tilde{f}(0_{b\mathbb{Z}}) = \tilde{f}(\pi(e(0))) = \rho(e(0)) = x$. Hence, for every $u \in \ker\pi$,
\[
    T^u x = \rho(u) = \tilde{f}(\pi(u)) = \tilde{f}(0_{b\mathbb{Z}}) = x.
\]
By Proposition~\ref{prop:bohr0_char}, $x$ is $\mathrm{Bohr}_0$-recurrent.
\end{proof}

\begin{Theorem}\label{thm:hom_bohr}
Let $f : (X, T) \to (Y, S)$ be a homomorphism of discrete dynamical systems. If $x \in X$ is $\mathrm{Bohr}_0$-recurrent, then $f(x) \in Y$ is $\mathrm{Bohr}_0$-recurrent.
\end{Theorem}

\begin{proof}
Let $u \in \ker\pi$ be arbitrary. Since $x$ is $\mathrm{Bohr}_0$-recurrent, Proposition~\ref{prop:bohr0_char} gives $T^u x = x$. Because $f$ is continuous and intertwines $T$ and $S$,
\[
    S^u(f(x)) = u\text{-}\lim_{n \in \mathbb{Z}} S^n(f(x)) = u\text{-}\lim_{n \in \mathbb{Z}} f(T^n x) = f\bigl(u\text{-}\lim_{n \in \mathbb{Z}} T^n x\bigr) = f(T^u x) = f(x).
\]
Since $u \in \ker\pi$ was arbitrary, Proposition~\ref{prop:bohr0_char} implies that $f(x)$ is $\mathrm{Bohr}_0$-recurrent.
\end{proof}

\begin{Theorem}\label{equal}
Suppose  $(X, T)$ is a dynamical system, and $x \in X$ is a $\mathrm{Bohr}_0$-recurrent point, and $y \in X$ is a uniformly recurrent point with $(x, y) \in P(X)$, then $x = y$. 
\end{Theorem}

\begin{proof} Suppose $x,y\in X$ is given as above.
Let $M := \{s \in \beta\mathbb{Z} : T^s x = T^s y\}$. Since $(x, y) \in P(X)$, $M$ is a non-empty closed left ideal of $(\beta\mathbb{Z}, +)$, and so it contains a minimal left ideal $L$ of $(\beta\mathbb{Z}, +)$. As $y$ is uniformly recurrent point, there exists a minimal idempotent $v \in K(\beta\mathbb{Z}, +)$ such that $T^v y = y$. Then $R := v + \beta\mathbb{Z}$ is a minimal right ideal of $(\beta\mathbb{Z}, +)$, and so $R \cap L$ is a group. Let $u \in R \cap L$ be the identity element.

Since $u \in R$ and $R$ is a minimal right ideal, we have $u + \beta\mathbb{Z} = R \ni v$, and so $u + v = v$. Hence we have
\[
    y = T^v y = T^{u + v} y = T^u(T^v y) = T^u y = T^u x = x.
\]
\end{proof}

\begin{Corollary}
	Suppose  $(X, T)$ is a minimal system, and $x \in X$ is a $\mathrm{Bohr}_0$-recurrent point, then $x$ is a distal point.
\end{Corollary}
\begin{proof}
	This follows since every $y \in X$ is uniformly recurrent.
\end{proof}

\begin{Theorem}\label{automorphic}
For the system  $(X, T)$ let $x \in X$ be a $\mathrm{Bohr}_0$-recurrent point, then $x$ is almost automorphic.
\end{Theorem}

\begin{proof}
Suppose $T^{n_i} x \to y$. We will show that every convergent subnet $(T^{-n_{i_j}} y)_{j \in E}$ converges to $x$. Let $z = \lim_j T^{-n_{i_j}} y$. By compactness of $\beta\mathbb{Z}$, passing to a subnet $(n_\alpha)_\alpha$, we may assume that $e(n_\alpha) \to p$ for some $p \in \beta\mathbb{Z}$. From continuity we have $e(-n_\alpha) \to -p$. Hence we have $T^p x = y$ and $T^{-p} y = z$. From Theorem \ref{member}(2) we know $(-p) + p \in \ker\pi$, and hence
\[
    z = T^{-p} y = T^{-p}(T^p x) = T^{(-p) + p} x = x.
\]
Thus $T^{-n_i} y \to x$.
\end{proof}

We enlist few problems here that we couldn't solve:

\begin{Problem}

For a discrete dynamical system $(X,T)$, and for any $Bohr_0$ recurrent point $x\in X$, are all points in the orbit of $x$,  $\mathcal{O}_T(x)$, $Bohr_0$ ?
\end{Problem}

\begin{Problem}
If $(X,T)$ is a minimal dynamical system, and $x\in X$ is a $Bohr_0$ recurrent point, then is $(X,T)$ an equicontinuous system?
\end{Problem}

\begin{Problem}
Under what conditions can distal points become $Bohr_0$ recurrent points?
\end{Problem}

\subsection{ Bohr-Ellis Theory}

Recall that $\Theta : (\beta\mathbb{Z},\lambda_1) \to (E(X, T),T)$ and $\pi: (\beta\mathbb{Z}, \lambda_1) \to (b\mathbb{Z}, R_a)$ are canonical continuous, surjective homomorphisms. And for the pointed dynamical  system $(X,T,x_0)$, considering their actions, $\beta \mathbb{Z} \cdot x_0 = \{p \cdot x_0: p \in \beta \mathbb{Z}\} = E(X,T)(x_0) =\{T^p(x_0): p \in \beta \mathbb{Z}\} = X$.  This gives, 

	\xymatrixrowsep{12mm}
\xymatrixcolsep{15mm}	
\begin{align*}
	\xymatrix{
		\beta \Z \cdot x_0 \ar[r]^{\pi} \ar@{=}[d]
		&   b \Z \cdot x_0  \\
	X =	E(X,T)(x_0)  \ \ar@<-2pt>[ru]_{\theta}	}
\end{align*}

 Here we note that $b \Z $ does not act on $X$. However   $\pi: \beta \Z \to b \Z$ defines a  relation 
$$R_\pi = R_\pi(\beta \Z) = \{(p,q) \in \beta \Z \times \beta \Z: \pi(p) = \pi(q)\}$$
is  a  $\lambda_1-$\emph{invariant closed equivalence relation} (ICER). This icer $ R_\pi $ on $ \beta \Z $ determines a quotient $ \beta \Z/R_\pi = b \Z$. Thus $b \Z$ acts on $x_0 \in X$ via this quotient through the homomorphism $\Theta$.  This defines the system $(b \Z \cdot x_0, R_a)$ where $R_a(p^* \cdot x_0) = R_a(p^*) \cdot x_0 = (p^* +_b a) \cdot x_0$,     since $R_a \pi = \pi \lambda_1$ and $T \Theta = \Theta \lambda_1$.

Thus, we can define $\theta: X \to b \Z \cdot x_0$ as  $\theta(T^p(x_0)) = \theta(\Theta(p) \cdot x_0) = \theta(p \cdot x_0) = \pi(p) \cdot x_0$. 

\begin{Proposition}
	The extension $\theta : X \to b\mathbb{Z} \cdot x_0$ is a continuous surjective semigroup homomorphism.
\end{Proposition} 
\begin{proof} The surjection is trivial.
	
	Let $T^p, T^q \in E(X, T)$ for $p, q \in \beta\mathbb{Z}$.   Then$$\begin{aligned} \theta(T^p \circ T^q(x_0)) &= \theta(\Theta(p) \circ \Theta(q)(\cdot x_0)) \\ &= \theta(\Theta(p + q)\cdot x_0) \\ &= \pi(p + q) \cdot x_0 \\ &= \pi(p) \cdot x_0 +_b \pi(q) \cdot x_0 \\ &= \theta(\Theta(p) \cdot x_0) +_b \theta(\Theta(q) \cdot x_0) \\ &= \theta(T^p(x_0)) +_b \theta(T^q(x_0)). \end{aligned}$$
\end{proof}

For any idempotent $T^u \in E(X, T)$, we note that
\begin{align*}
\theta(T^u(x_0)) &= \theta\bigl((T^u \circ T^u)(x_0)\bigr) = \theta\bigl(\Theta(u + u) \cdot x_0\bigr) = \pi(u + u) \cdot x_0 \\
&= \pi(u) \cdot x_0 +_b \pi(u) \cdot x_0 = \theta(T^u(x_0)) +_b \theta(T^u(x_0))
\end{align*}  in the group $b\mathbb{Z}$, and so $\theta(T^u(x_0)) = 0_{b\mathbb{Z}} \cdot x_0$.



\begin{Proposition}\label{eqprop}
	Let $I$ be a minimal ideal in $E(X, T)$. Then $\theta(I(x_0)) = b\mathbb{Z} \cdot x_0$.
\end{Proposition}
\begin{proof}
	Note that $(I, T)$ is a minimal system and since $I = \operatorname{cl}\{T^n(T^u) : n \in \mathbb{Z}\}$ for $T^u \in J_I$, we have
	
	$$\begin{aligned} \theta(I(x_0)) &= \theta(\operatorname{cl}\{T^{n+u}(x_0) : n \in \mathbb{Z}\}) \\ &= \operatorname{cl}\{\theta(T^{n+u}(x_0)) : n \in \mathbb{Z}\} \qquad \text{[since } I \text{ is compact]} \\ &= \operatorname{cl}\{\pi(n+u) \cdot x_0: n \in \mathbb{Z}\} \\ &= \operatorname{cl}\{R_a^n(0_{b\mathbb{Z}}) \cdot x_0 : n \in \mathbb{Z}\} \\
		&= \operatorname{cl}\{R_a^n(0_{b\mathbb{Z}})  : n \in \mathbb{Z}\} \cdot x_0 \qquad \text{[since } \operatorname{cl}\{R_a^n(0_{b\mathbb{Z}})  : n \in \mathbb{Z}\} \text{ is compact]}\\
		 &= b\mathbb{Z} \cdot x_0. \end{aligned}$$
\end{proof}

\begin{Theorem}\label{ex}
	Let $I$ be a minimal ideal in $E(X, T)$ and $T^u \in J_I$ be a minimal idempotent, then  $\theta(T^u I(x_0)) = b\mathbb{Z} \cdot x_0$ and $T^u I(x_0) / \ker(\theta\vert{}_{T^u I(x_0)}) \cong b\mathbb{Z} \cdot x_0$.
\end{Theorem}
\begin{proof}
	Since $\theta : E(X, T)(x_0) \to b\mathbb{Z} \cdot x_0$  is a continuous homomorphism and $\theta(I(x_0)) = b\mathbb{Z} \cdot x_0$ with $I(x_0)$ being minimal subset of $X$, we just prove that $\theta\vert{}_{T^u I(x_0)} : T^u I (x_0)\to b\mathbb{Z} \cdot x_0$ is a surjective group homomorphism. W.L.O.G. we denote $\theta\vert{}_{T^u I(x_0)}$ also by $\theta$. Note that $T^u I \subset I$ is a group with identity $T^u$. Now$$\begin{aligned} \theta(T^u I(x_0)) &= \theta(T^u \circ \{T^p : T^p \in I\}(x_0)) \\ &= \theta(T^u(x_0)) +_b \theta(\{T^p : T^p \in I\}(x_0)) \\ &= 0_{b\mathbb{Z}} \cdot x_0 +_b \theta(I) \cdot x_0 \\ &= 0_{b\mathbb{Z}} \cdot x_0 +_b b \Z \cdot x_0 \\ &= b\mathbb{Z} \cdot x_0.  \end{aligned}$$ Thus $\theta$ on $T^u I(x_0)$ is surjective, and is a group homomorphism from $T^u I(x_0)$ to $b\mathbb{Z} \cdot x_0$. Hence, $T^u I(x_0) / \ker(\theta\vert{}_{T^u I(x_0)}) \cong b\mathbb{Z} \cdot x_0$.
\end{proof}

\begin{Corollary}
	Let $I$ be a minimal ideal in $E(X, T)$ such that for some $T^u \in J_I$, $\ker\theta \cap T^u I(x_0) = \{T^u(x_0)\}$. Then $T^u I(x_0) \cong b\mathbb{Z} \cdot x_0$.
\end{Corollary}

\begin{Corollary}
	Let $I$ be a minimal ideal in $E(X, T)$ such that for every $T^u \in J_I$, $\ker\theta \cap T^u I(x_0) = \{T^u(x_0)\}$. Then $Ix_0$ is a union of copies of $b\mathbb{Z} \cdot x_0$.
\end{Corollary}

\begin{Theorem}\label{newmax}
	$(b\mathbb{Z} \cdot x_0, R_a)$ is the maximal equicontinuous factor of $(X, T)$.
\end{Theorem}
\begin{proof}
	Note that $\theta : (X, T) \to (b\mathbb{Z} \cdot x_0, R_a)$ is a homomorphism where $\theta(T^p(x_0))=\theta(\Theta(p) \cdot x_0) = \pi(p) \cdot x_0$. From Theorem \ref{max}, $(b\mathbb{Z}, R_a)$ is the maximal equicontinuous factor of $(\beta\mathbb{Z}, \lambda_1)$.

	Suppose $(Y, S)$ is another equicontinuous factor of $(X, T)$. Since $(X, T)$ is point transitive, then $(Y, S)$ is also point transitive and hence $(Y, S)$ is minimal. Thus $(Y, S)$ is a minimal equicontinuous factor of $(\beta\mathbb{Z} \cdot x_0, \lambda_1)$, and hence also a factor of $(b\mathbb{Z} \cdot x_0, R_a)$ since $(b\mathbb{Z}, R_a)$ is the maximal equicontinuous factor of $(\beta\mathbb{Z}, \lambda_1)$.
\end{proof}

This homomorphism   $\theta: X  \to b \Z x_0$ defines a  relation 
$$R_\theta = R_\theta(X) = \{(T^p(x_0),T^q(x_0)) \in X \times X: \theta(T^p(x_0)) = \theta(T^q(x_0))\}$$
is  a  $T-$\emph{invariant closed equivalence relation} (ICER). This icer $ R_\theta $ on $ X $ determines the quotient $ X/R_\theta = b \Z \cdot x_0 $. 

It is known that  $S_{eq}$ is called the equicontinuous structure relation if it is the smallest closed equivalence relation, such that $X / S_{eq}$ is the maximal equicontinuous factor.

\begin{Corollary}
	The dynamical systems $(X/R_\theta,T)$ and $(b\mathbb{Z}x_0,R_a)$ are topologically conjugate. And so the equivalence structure relation  for the pointed system $(X,T, x_0)$ is $S_eq = R_\theta$.
\end{Corollary}

\begin{Theorem}
	$(b\mathbb{Z} \cdot x_0, R_a)$ is an equicontinuous and minimal system.
\end{Theorem}
\begin{proof} For an entourage $\alpha$ there exists entourage $\beta$ such that 
	if  $({R_a}^n(p^*) \cdot x_0, p^* \cdot x_0) \in \beta$ 	
	and $(q^* \cdot x_0, p^* \cdot x_0) \in \beta$, 	
	since the evaluation map $\operatorname{ev}$ is continuous and $(b\mathbb{Z}, R_a)$ is equicontinuous, then $(R_a^n(q^*) \cdot  x_0, p^*\cdot x_0) \in \alpha$. Thus $(b\mathbb{Z} \cdot x_0, R_a)$ is equicontinuous by Theorem \ref{fc}. Also $(b\mathbb{Z} \cdot x_0, R_a)$ is transitive and so minimal.
\end{proof}

\begin{Remark}
	Note that $(b\mathbb{Z} \cdot x_0, R_a)$ is a minimal, equicontinuous discrete dynamical system and so $E(b\mathbb{Z} \cdot x_0, R_a) \cong b\mathbb{Z} \cdot x_0$. 
\end{Remark}

\begin{Remark}
	Enveloping semigroups are used to determine the structure of equicontinuous minimal flows. Whereas Bohr compactification can help determine the maximal equicontinuous flows.
\end{Remark}

\subsection{Maximal Equicontinuous Factor of Morse-Thue System}

Using our theory, in this section we compute the maximal equicontinuous factor of Morse-Thue System.

\begin{Definition}
	The Morse–Thue system (also called the Thue–Morse subshift) is the substitution dynamical system $(X, \sigma)$ generated by the substitution $Q$ on the binary alphabet $\mathcal{A} = \{0, 1\}$ defined by
	$$Q(0) = 01, \qquad Q(1) = 10.$$
\end{Definition}

We have four bi-infinite sequences that serve as fixed points of $Q$,

\begin{align*}
	\mathfrak{a} = \ldots 1001011001101001.1001011001101001 \ldots \\
	\mathfrak{b} = \ldots 0110100110010110.1001011001101001 \ldots \\
	\tilde{\mathfrak{a}} = \ldots 0110100110010110.0110100110010110 \ldots\\
	\tilde{\mathfrak{b}} = \ldots 1001011001101001.0110100110010110 \ldots \\
\end{align*}

where $\tilde{y}$ denotes the \emph{dual} of $y$ in $\{0,1\}^{\Z}$.

The Morse-Thue substitution system is $(X, \sigma)$ where  $X = \overline{\cO(x)}$ can be defined uniquely for any $x \in \{a,b,\tilde{a}, \tilde{b}\}$. The system $(X, \sigma)$ is a minimal subsystem of the \emph{$\emph{2}-$shift}. We consider it as the pointed system $(X, \sigma, \mathfrak{a})$.

We determine  the  maximal equicontinuous factor of $(X,\sigma, \mathfrak{a})$.

	Following the calculations in \cite{HJ}, here $E(X, \sigma)$ has exactly four minimal  idempotents $\sigma^{u_1}, \sigma^{v_1}, \sigma^{u_2}, \sigma^{v_2}$ such that they  are the identity off the orbits of $\mathfrak{a},\mathfrak{b},\tilde{\mathfrak{a}}, \tilde{\mathfrak{b}}$ and on the orbits of $\mathfrak{a},\mathfrak{b},\tilde{\mathfrak{a}}, \tilde{\mathfrak{b}}$ are defined as:

	\begin{align*}		
		\sigma^{u_1}:  \mathfrak{a} \to \mathfrak{a} ; \ \tilde{\mathfrak{a}} \to \tilde{\mathfrak{a}} ; \ \mathfrak{b} \to \mathfrak{a} ; \ \tilde{\mathfrak{b}} \to \tilde{\mathfrak{a}}\\
		\sigma^{v_1}: \mathfrak{a} \to \mathfrak{a} ; \ \tilde{\mathfrak{a}} \to \tilde{\mathfrak{a}} ; \ \mathfrak{b} \to \tilde{\mathfrak{a}} ; \ \tilde{\mathfrak{b}} \to \mathfrak{a}\\ 
		\sigma^{u_2}: \mathfrak{a} \to \mathfrak{b} ; \ \tilde{\mathfrak{a}} \to \tilde{\mathfrak{b}} ; \ \mathfrak{b} \to \mathfrak{b} ; \ \tilde{\mathfrak{b}} \to \tilde{\mathfrak{b}}\\
		\sigma^{v_2}: \mathfrak{a} \to \tilde{\mathfrak{b}} ; \ \tilde{\mathfrak{a}} \to \mathfrak{b} ; \ \mathfrak{b} \to \mathfrak{b} ; \ \tilde{\mathfrak{b}} \to \tilde{\mathfrak{b}}\\
	\end{align*}
	
	Note that,  $\sigma^{u_1} \sim \sigma^{v_1}$ and $\sigma^{u_2} \sim \sigma^{v_2}$, and $E(X)$ here has two minimal left ideals $\I, \K$ such that $\sigma^{u_1}, \sigma^{u_2} \in \I$ and $\sigma^{v_1}, \sigma^{v_2} \in \K$. And all the  points off the orbits of $\mathfrak{a},\mathfrak{b},\tilde{\mathfrak{a}}, \tilde{\mathfrak{b}}$ are precisely the distal points in the ambit $ (X, \sigma,\mathfrak{a})$.
	
	Further note that, 
	
	\begin{align*}		
		\sigma^{2 \cdot 4^k}(\mathfrak{a}) \longrightarrow  \ \tilde{\mathfrak{a}} \ \longleftarrow \sigma^{-2 \cdot 4^k}(\mathfrak{a}) ;\\
		\sigma^{2 \cdot 4^k}(\tilde{\mathfrak{a}}) \longrightarrow  \ \mathfrak{a} \ \longleftarrow \sigma^{-2 \cdot 4^k}(\tilde{\mathfrak{a}}) ;\\ 
		\sigma^{2 \cdot 4^k}(\mathfrak{b}) \longrightarrow  \ \tilde{\mathfrak{a}} \longleftarrow \sigma^{-2 \cdot 4^k}(\tilde{\mathfrak{b}}) ;\\
		\sigma^{2 \cdot 4^k}(\tilde{\mathfrak{b}}) \longrightarrow  \ \mathfrak{a} \longleftarrow \sigma^{-2 \cdot 4^k}(\mathfrak{b}) ;\\
	\end{align*}
	
	Again $\I = \sigma^{u_1} \I \cup \sigma^{u_2} \I$ where both $\sigma^{u_i} \I$ are groups with identity $\sigma^{u_i}$ for $i = 1,2$.
	
	Let $\sigma^{2 \cdot 4^k} \longrightarrow \sigma^{p} \in \I$. Then $\sigma^{u_1}\sigma^{2 \cdot 4^k}(\mathfrak{a}) = \sigma^{2 \cdot 4^k}(\sigma^{u_1} (\mathfrak{a})) = \sigma^{2 \cdot 4^k}(\mathfrak{a}) \longrightarrow \tilde{\mathfrak{a}}$. Thus $\sigma^{u_1}\sigma^{p}(\mathfrak{a})
	= \tilde{\mathfrak{a}}$. Similarly $\sigma^{u_1}\sigma^{p}(\tilde{\mathfrak{a}})= \mathfrak{a}$. Thus for $\sigma^{u_1}\sigma^{p} \in \sigma^{u_1} \I$ we have $\sigma^{u_1}\sigma^{p}(y)
	= \tilde{y}$(the dual of $y$) for every $y \in \sigma^{u_1}X$. Thus $\sigma^{u_1}\sigma^{p} \in \sigma^{u_1} \I$ is just the flip transformation. Again $\sigma^{u_1} \I$ contains the identity transformation.
	
	Suppose $\sigma^{u_1}\sigma^{q} \in \sigma^{u_1} \I$ such that $\sigma^{u_1}\sigma^{q}\notin \{$ identity, flip $\}$. Let $\sigma^{q}(\mathfrak{a}) = \sigma^{q}(\sigma^{u_1}(\mathfrak{a}))  
	= z \in X$. Then there exists net $\{n_k\}$ such that $\sigma^{n_k} \longrightarrow \sigma^{q} \in \I$. Then $\sigma^{n_k}(\sigma^{u_1}(\mathfrak{a})) = \sigma^{u_1}(\sigma^{n_k}(\mathfrak{a})) \longrightarrow \sigma^{q}(\mathfrak{a}) = z \in \sigma^{u_1}\I(\mathfrak{a})$.
	
	Since for the substitution $Q$,  $|{Q(i)|} = 4$ for $i = 0,1$ and so $n_k = 4^{m_k} + r_k$ where $r_k \in \{0, 1, \ldots, 4^{m_k}-1\}$. Also $\sigma^{n_k}(\mathfrak{a}) \longrightarrow z \in X$ holds. Hence, for this convergence to hold we can take $r_j = r_{j+1} = r$ for sufficiently large $j$.
	This means that as $k \to \infty$, $\sigma^{n_k}(\mathfrak{a})_{[-4^{m_k}, 4^{m_k}]} = z_{[-4^{m_k}, 4^{m_k}]}$ and can disagree  in the  boundary indices ${[-4^{m_k}-r, -4^{m_k}]}$ and ${[4^{m_k}, 4^{m_k}+r]}$. But $\sigma^{m_k+r}(\mathfrak{a}) \longrightarrow z$ and so either or both or none of $\mathfrak{a}_{[-4^{m_k}-r, -4^{m_k}]} = \widetilde{{z_{[-4^{m_k}-r, -4^{m_k}]}}}$ and $\mathfrak{a}_{[4^{m_k}, 4^{m_k}+r]} = \widetilde{{z_{[4^{m_k}, 4^{m_k}+r]}}}$ holds. This leads to four possibilities. And this is true for all $k$. Hence  $ \sigma^{u_1} \I  \cong \Z(4)$ - the group of 4 adic integers.
	
	Now by Theorem \ref{ex}, $ \sigma^{u_1} \I (\mathfrak{a})/ ker(\theta)_{|_{\sigma^{u_1} \I(\mathfrak{a})}} \cong b\Z \cdot \mathfrak{a}$ and so $(b\Z \cdot \mathfrak{a}, R_a)$ is the  maximal equicontinuous factor of $(X,\sigma)$.

Note that this computation agrees with 

\begin{Theorem}
	[\cite{M}, Theorem 5.09] Let $ Q $ be an aperiodic substitution of constant
	length $ r $ which is injective on letters. Then its maximal equicontinuous factor is $ Z_{h(Q )} \times Z(r) $. 
\end{Theorem}

Here $h(Q)$ = Height of the substitution which is $1$ in this case.

 Also note that in $(X,\sigma)$ every point is uniformly recurrent, but no point is $ Bohr_0 $ recurrent.

\subsection*{Acknowledgement:} The project is supported by the ANRF NPDF grant (reference no.~PDF/2026/001278).

\end{document}